\documentclass[12pt]{article}
\usepackage[english]{babel}
\usepackage[utf8]{inputenc}
\usepackage[T1]{fontenc}
\usepackage{paralist}
\usepackage{graphicx}
\usepackage{epstopdf}
\usepackage{parskip}
\usepackage{caption}
\usepackage{csquotes}
\usepackage{mathtools,amssymb,amsfonts,amsthm}
\usepackage[breaklinks,colorlinks=true]{hyperref}
\hypersetup{urlcolor=blue, citecolor=red}
\usepackage[capitalise]{cleveref}

\theoremstyle{plain}
\newtheorem{theorem}{Theorem}[section]
\newtheorem{lemma}[theorem]{Lemma}
\newtheorem{proposition}[theorem]{Proposition}
\newtheorem{corollary}[theorem]{Corollary}
\theoremstyle{definition}
\newtheorem{definition}[theorem]{Definition}

\theoremstyle{remark}
\newtheorem{remark}[theorem]{Remark}

\crefname{theorem}{Theorem}{Theorems}
\crefname{lemma}{Lemma}{Lemmas}
\crefname{proposition}{Proposition}{Propositions}
\crefname{corollary}{Corollary}{Corollaries}
\crefname{definition}{Definition}{Definitions}
\crefname{example}{Example}{Examples}
\crefname{remark}{Remark}{Remarks}

\newcommand{\pdv}[2]{\frac{\partial #1}{\partial #2}}
\DeclarePairedDelimiter{\set}{\lbrace}{\rbrace}
\newcommand{\RR}{\mathbb{R}}
\newcommand{\dd}{\mathrm{d}}
\newcommand{\Reeb}{\mathcal{R}}
\newcommand*{\ann}[1]{{#1}^{\circ}}
\newcommand*{\contr}[1]{\iota_{#1}}
\newcommand*{\orth}[1]{{#1}^{\bot}}
\newcommand*{\orthL}[1]{{}^{\bot}{#1}}
\newcommand{\MR}{\mathcal{M}\times\RR}
\newcommand{\PQ}{T^{*}Q\times\RR}
\DeclareMathOperator{\rank}{rank}
\DeclareMathOperator{\Ker}{Ker}

\title{The contact Eden bracket: the evolution of the observables}

\author{
V{\'\i}ctor M. Jim\'enez\\
{\small \href{mailto:victor.jimenez@mat.uned.es}{victor.jimenez@mat.uned.es}}\\
{\small ORCID: \href{https://orcid.org/0000-0003-3135-3303}{0000-0003-3135-3303}}\\
{\small Universidad Nacional de Educación a Distancia (UNED)}\\
{\small Departamento de Matemáticas Fundamentales}\\
{\small Calle de Juan del Rosal 10, 28040, Madrid, Spain}
\and
Manuel de Le\'on\\
{\small \href{mailto:mdeleon@icmat.es}{mdeleon@icmat.es}}\\
{\small ORCID: \href{https://orcid.org/0000-0002-8028-2348}{0000-0002-8028-2348}}\\
{\small Instituto de Ciencias Matem\'aticas, Campus Cantoblanco}\\
{\small Consejo Superior de Investigaciones Cient\'ificas}\\
{\small C/ Nicol\'as Cabrera, 13--15, 28049, Madrid, Spain}\\
{\small and}\\
{\small Real Academia de Ciencias Exactas, F\'isicas y Naturales}\\
{\small C/ Valverde, 22, 28004 Madrid, Spain}
}

\begin{document}
\maketitle

\begin{abstract}
We study the evolution of observables in nonholonomic contact Hamiltonian systems, that is, mechanical systems with a dissipation of contact type that are also subject to linear nonholonomic constraints. Using the contact Eden bracket, defined through the projection $\gamma$ of the phase space onto the constraint submanifold along the reaction forces, we show that the constrained evolution of an observable $f$ coincides with the unconstrained evolution of $f\circ\gamma$. We introduce \emph{holonomic observables}, whose evolution is not affected by the constraints, and characterise them in several equivalent ways. In particular, an observable is holonomic if and only if the reaction force does not act on it. Observables satisfying the Chetaev condition are holonomic, and on them the contact Eden bracket coincides with the canonical Jacobi bracket. Their subalgebra is, however, never closed under this bracket. For several constraints we introduce a contact reaction-annihilator distribution, which characterises the holonomic observables of momentum type. We also prove a nonholonomic contact Noether theorem: horizontal symmetries produce momenta that are dissipated at the same rate as the energy, and their quotients are first integrals. The examples (the Chaplygin sleigh, the rolling disk, a system in a heterogeneous medium and the Chaplygin sphere) show that a position-dependent dissipation can change the set of holonomic observables. For the Chaplygin sphere, the angular momentum about the contact point decays exponentially, and for a homogeneous ball, as in the frictionless case, every observable is holonomic, although the constraints are nonholonomic.
\end{abstract}



\tableofcontents

\section{Introduction}

The study of mechanical systems with nonholonomic constraints is a classical topic of great interest in the engineering sciences \cite{BLOCH1,Neimark1972}. A distinguished feature of these systems is that their dynamics is no longer described by a Poisson bracket, but by an almost-Poisson (nonholonomic) bracket \cite{VdSM,KoonMarsden1997,CaLeDi99,IbLeMa}. Recently, the authors have studied these systems in the context of contact geometry, which allows us to consider systems with dissipation \cite{primero,segundo}. Contact Hamiltonian systems have experienced a revival in recent years (see \cite{Bravetti2017,BCT2017,deLeon2019a,deLeon2020b}), especially because of their applications to thermodynamics \cite{Bravetti2018a} and to mechanical systems with friction \cite{CCM2018}. Constrained contact Lagrangian systems have also been studied in \cite{LLMR2021}.

The equations of motion of nonholonomic contact systems, as well as the nonholonomic brackets that describe the dynamics on the constraint submanifold, were obtained in \cite{primero,segundo}. The nonholonomic bracket is obtained from a decomposition of the phase space along the constraint submanifold and the corresponding projections. For mechanical Lagrangians, i.e., those coming from a Riemannian metric on the configuration space (and a potential that may depend on the dissipative variable), the decomposition can be refined. The nonholonomic bracket can then be expressed in a simple and computationally tractable way using a projection $\gamma$. We keep this notation from the original papers of Eden \cite{eden1,eden2}, and we call the resulting bracket the \emph{contact Eden bracket}. The symplectic counterpart of this construction was revisited in \cite{EdenRevisited,deleonetal}.

In this paper we use the contact Eden bracket to study the \emph{evolution of the observables}. Our main contributions are the following.
\begin{enumerate}[(i)]
\item The evolution of an observable $f$ in the nonholonomic system coincides with the evolution of the observable $f\circ\gamma$ in the unconstrained system (\cref{prop:fgamma}).
\item We introduce \emph{holonomic observables}, whose evolution is not affected by the constraints, and characterise them in several equivalent ways (\cref{th:characterization}). In particular, an observable is holonomic if and only if the reaction force does not act on it (\cref{th:multipliers}).
\item Every observable satisfying the Chetaev condition is holonomic. On the subalgebra of such observables, the contact Eden bracket coincides with the canonical Jacobi bracket (\cref{th:Chetaevsubspace}). The proofs are intrinsic and rely on the identity $\dd(f-f\circ\gamma)=\dd f\circ\mathcal{Q}$ on the constraint submanifold (\cref{lemma:key}).
\item We study the algebraic structure of these classes of observables. The Chetaev subalgebra is never closed under the Jacobi bracket; for momenta of sections of $\mathcal{D}$, closure is equivalent to the integrability of the constraints (\cref{prop:algebra}). For several constraints, the holonomic observables of momentum type are characterised by a \emph{contact reaction-annihilator distribution} (\cref{th:momentumtype}). This is the contact counterpart of the distribution introduced by Fassò, Ramos and Sansonetto \cite{FRS2007}.
\item We relate holonomic observables with dissipated quantities and prove a \emph{nonholonomic contact Noether theorem} (\cref{th:noether}). Horizontal symmetries produce momenta that are dissipated at the same rate as the energy, and their quotients are first integrals of the dissipative nonholonomic dynamics.
\item We give an algebraic description of all these objects (\cref{sec:algebraic}), in the spirit of the reduction of Jacobi algebras of \cite{IbLeMa1997}. The projection $\gamma$ splits the algebra of observables as $\mathcal{A}_\gamma\oplus\mathcal{J}$, and the contact Eden bracket is the projection of the Jacobi bracket onto $\mathcal{A}_\gamma$. The Chetaev and holonomic observables are $\mathcal{A}_\gamma\oplus\mathcal{J}^{(2)}$ and $\mathcal{A}_\gamma\oplus\mathcal{J}_H$ for two ideals $\mathcal{J}^{(2)}\subseteq\mathcal{J}_H$. By contrast, the reduced Jacobi algebra of the constraint ideal does not contain the configuration observables (\cref{th:algebraic,prop:qnotinN}).
\item We illustrate the results with four examples. For the Chaplygin sleigh, holonomic observables are exactly those satisfying the Chetaev condition (\cref{th:sleigh}). For the rolling disk we obtain dissipated momenta. A system in a heterogeneous dissipative medium shows that the dependence of the dissipation on the position changes the set of holonomic observables (\cref{sec:heterogeneous}). Finally, for the Chaplygin sphere the three components of the angular momentum about the contact point are dissipated at the rate of the energy (\cref{prop:sphereK}). The holonomic observables depend on the inertia tensor. If the inertia tensor is not a multiple of the identity, they are, among the observables of momentum type, exactly the Chetaev ones. If the ball is homogeneous, the reaction force vanishes and every observable is holonomic (\cref{prop:sphereHol}); this is classical without friction, and the point is that it survives linear friction.
\end{enumerate}

Let us state precisely what is new with respect to our previous work. The equations of motion of nonholonomic contact systems, the general framework of constrained contact Hamiltonian systems and the nonholonomic brackets, including the contact Eden bracket, were obtained in \cite{primero,segundo}. A preliminary version of the present paper \cite{JdL2025arXiv} contains the evolution formula $X_{H,\mathcal{M}}(f)=X_H(f\circ\gamma)$ of \cref{prop:fgamma} and the coincidence of the contact Eden bracket with the Jacobi bracket on the observables satisfying the Chetaev condition, both with proofs in local coordinates and without examples. It also states that every function that is constant on $\MR$ is a Casimir function; as shown in \cref{sec:observables}, this holds only for functions vanishing on $\MR$. All the other results are new: the notion of holonomic observable and its characterisations, in particular through the Lagrange multipliers (\cref{th:characterization,th:multipliers}); the intrinsic proofs based on \cref{lemma:key}; the structural results of \cref{sec:structure}, including the contact reaction-annihilator distribution and the effect of a position-dependent dissipation; the nonholonomic contact Noether theorem; the algebraic description of \cref{sec:algebraic}; and the four examples. In these examples, two facts are elementary and we do not claim them as new: the time reparametrization of \cref{rem:reparam}, valid for any purely kinetic system with linear friction, and the vanishing of the reaction force for a homogeneous ball, which is classical without friction. We use them to explain the exponential decay of the momenta and to show that the converse of some of our results fails. In the conservative case, the reaction-annihilator distribution and the corresponding Noether theorem are due to Fass\`o, Ramos and Sansonetto \cite{FRS2007}, and Noether theorems for contact systems without constraints were obtained in \cite{deLeon2020b,Gaset2019}. \Cref{th:momentumtype,th:noether} combine both settings; the genuinely contact phenomenon is that the dissipative variable $z$ enters the reaction forces and can reduce the set of holonomic observables.

The paper is structured as follows. In \cref{sec:contact_jacobi} we recall constrained contact Hamiltonian systems of mechanical type and the projectors associated with the constraints. In \cref{sec:observables} we recall the contact Eden bracket, introduce holonomic observables and study their relation with the Chetaev condition. We then give several characterisations of holonomic observables. \Cref{sec:structure} contains the structural results, and \cref{sec:noether} deals with dissipated quantities and the Noether theorem. In \cref{sec:algebraic} we describe all these objects in the algebraic language of Jacobi algebras, following \cite{IbLeMa1997}. \Cref{sec:examples} is devoted to the examples, and \cref{sec:conclusions} contains conclusions and future work.

\section{Constrained contact Hamiltonian systems}\label{sec:contact_jacobi}

Let $Q$ be an $n$-dimensional manifold. The canonical contact form of $\PQ$ is
\begin{equation}
    \eta_{Q} = \dd z - \theta_{Q} = \dd z - p_{i}\, \dd q^{i},
\end{equation}
where $(q^{i}, p_{i}, z)$ are canonical coordinates of $\PQ$, and its Reeb vector field is $\Reeb_{Q} = \pdv{}{z}$. We have the vector bundle isomorphism
\begin{equation}\label{eq:flat_iso}
    \begin{aligned}
        {\flat}_{Q} : T(\PQ)&\to T^*(\PQ) ,\\
         v &\mapsto \contr{v}  \dd \eta_{Q} + \eta_{Q} (v)\,  \eta_{Q},
    \end{aligned}
\end{equation}
whose inverse is denoted by $\sharp_Q$. Given a \emph{Hamiltonian function} $H\in C^\infty(\PQ)$, the \emph{contact Hamiltonian vector field} $X_H$ is defined by
\begin{equation}\label{ContNH33}
    {\flat}_{Q} (X_H) = \dd H - (\Reeb_{Q} (H) + H) \, \eta_{Q}.
\end{equation}
Locally,
\begin{equation}\label{ContNH34}
    X_{H} =\pdv{H}{p_i}\pdv{}{q^i}  -\left(\pdv{H}{q^i}  +p_{i} \pdv{H}{z}\right) \pdv{}{p_{i}}    + \left( p_{i} \pdv{H}{p_{i}}-H\right)\pdv{}{z},
\end{equation}
so its integral curves satisfy the \emph{contact Hamiltonian equations}
\begin{equation}\label{ContNH35}
\begin{gathered}
\frac{\dd q^{i}}{\dd t} =    \pdv{H}{p_{i}},\qquad
\frac{\dd p_{i}}{\dd t} =  - \pdv{H}{q^{i}}  - p_{i} \pdv{H}{z},\\
\frac{\dd z}{\dd t} =   p_{i} \pdv{H}{p_{i}}-H .
\end{gathered}
\end{equation}
Note that $\eta_Q(X_H)=-H$ and $\flat_Q(\Reeb_Q)=\eta_Q$.

Rather than following the trajectories themselves, it is often more meaningful to examine the evolution of the physical quantities that depend on the state. These \emph{observables} are smooth functions $f\in C^\infty(\PQ)$, such as the energy, the momenta or the generalised coordinates. \emph{The evolution of the observables of a nonholonomic system is the central topic of this paper.}

The contact structure induces the \emph{contact bracket}, which is a Jacobi bracket: for $f,g \in C^\infty(\PQ)$,
\begin{equation}\label{ContNH15}
  \set{f,g} = -\dd \eta_{Q}\big(\sharp_{Q}(\dd f), \sharp_{Q}(\dd g)\big) - f\, \Reeb_{Q}(g) + g\, \Reeb_{Q}(f).
\end{equation}

\begin{theorem}[\cite{deLeon2019a}]\label{genesteteorema23}
  For all $f,g\in C^\infty(\PQ)$,
    \begin{equation}\label{eq:bracketXf}
      \set{f,g}=X_{f}(g) + g\, \Reeb_{Q} (f).
    \end{equation}
    In particular, the contact bracket provides the evolution of the observables:
    $X_{H}(f) = \set{H,f} - f\, \Reeb_{Q} (H)$.
\end{theorem}

\begin{remark}\label{rem:constants}
Unlike a Poisson bracket, the contact bracket does not vanish on constants: if $c\in\RR$, then $\set{f,c}=c\,\Reeb_Q(f)$. In particular, $\set{1,f} = -\Reeb_Q(f)$.
\end{remark}

Let us define the $2$-tensor
$
    \omega_Q = \dd \eta_Q + \eta_Q \otimes \eta_Q,
$
so that $\flat_Q(v)=\omega_Q(v,\cdot)$ (see \cref{eq:flat_iso}).

\begin{definition}
Let $\mathcal{D}$ be a distribution on $\PQ$. The \emph{right} and \emph{left orthogonal complements} of $\mathcal{D}$ with respect to $\omega_Q$ are
\begin{equation*}
    \begin{aligned}
        \orth{\mathcal{D}}  &=
          \set{v \in T(\PQ) \mid \omega_{Q}(w,v) = 0,\ \forall w\in \mathcal{D}}
          = \ann{({\flat}_{Q}(\mathcal{D}))},\\
        \orthL{\mathcal{D}} &=
          \set{v \in T(\PQ)\mid \omega_{Q}(v,w) = 0,\ \forall w \in \mathcal{D}} = \flat_{Q}^{-1}(\ann{\mathcal{D}}).
    \end{aligned}
\end{equation*}
\end{definition}

In general, a constrained contact Hamiltonian system is given by a $(2n+1)$-dimensional contact manifold $(P, \eta)$ and a Hamiltonian function $H : P \rightarrow \RR$. The constraints are encoded in an embedded submanifold $M$ of $P$, called the \emph{constraint submanifold}, and in a regular distribution $F$ on $P$ along $M$, which characterises the \emph{reaction forces} through its annihilator $\ann{F}$ \cite{segundo}.

\begin{definition}\label{ContNH28}
A \emph{constrained contact Hamiltonian system} is a quintuple $(P, \eta, H, M, F)$, where $H : P \rightarrow \RR$ is a Hamiltonian function on a contact manifold $(P,\eta)$, $M$ is an embedded submanifold of $P$, and $F$ is a regular distribution on $P$ along $M$.
\end{definition}

\begin{definition}\label{ContNH17}
Let $(P, \eta, H, M, F)$ be a constrained contact Hamiltonian system. A function $f \in C^{\infty}(P)$ satisfies the \emph{Chetaev condition} if $(\dd f)_{\vert M} \in \ann{\big(\orthL{F}\big)}$.
\end{definition}

In this paper we consider the contact manifold $(\PQ, \eta_{Q})$ and Hamiltonian functions induced by Lagrangians of \emph{mechanical type}. That is, there exists a Riemannian metric $g$ on $Q$ such that
$$L (v_{q},z) = \frac{1}{2}g( v_{q},v_{q}) - V( q,z), \qquad \forall\, (v_{q},z) \in T_{q}Q\times \RR.$$
Here $T(v_{q})= \frac{1}{2}g( v_{q},v_{q})$ is the \emph{kinetic energy} and $V$ is the \emph{potential energy}, which may depend on the variable $z$. The constraints are purely kinematic and linear. They are given by a regular distribution $\mathcal{D}$ on $Q$ of corank $k$, locally described by independent linear constraint functions:
\begin{equation} \label{5}
\mathcal{D}=\left\{v\in TQ \mid \Phi^a(v)=0,\ a=1,\dots,k\right\},\qquad \Phi^a = \Phi^a_i (q)\, \dd q^i .
\end{equation}
We use the same symbol $\Phi^a$ for the linear function $\Phi^a_i(q)\dot q^i$ on $TQ$ and for the corresponding $1$-form. Thus $\set{\Phi^a}$ is a local basis of $\ann{\mathcal{D}}$.

Let $\flat_{g}:TQ\to T^*Q$ be the musical isomorphism of $g$ and $\sharp_g=\flat_g^{-1}$. The Legendre transformation maps $\mathcal{D}\times\RR$ onto $\flat_{g}(\mathcal{D}) \times \RR$. We denote
$$\mathcal{M} = \flat_{g}(\mathcal{D}) = \ann{\big(\mathcal{D}^{\perp_{g}}\big)},$$
which is a vector subbundle of $T^{*}Q$ isomorphic to $\mathcal{D}$; here $\mathcal{D}^{\perp_{g}}$ is the $g$-orthogonal complement of $\mathcal{D}$. The associated Hamiltonian function is
\begin{equation}\label{ContNH14}
    H ( q^{i} , p_{i} , z ) = \frac{1}{2} g^{ij}p_{i}p_{j} + V( q^{i} , z),
\end{equation}
where $(g^{ij})$ is the inverse matrix of $(g_{ij})$. The function $\overline{T}( q^{i}, p_{i}, z ) = \frac{1}{2} g^{ij}p_{i}p_{j}$ is the \emph{kinetic energy} on the phase space. The submanifold $\MR$ is given by the vanishing of the functions
\begin{equation}\label{eq:psi}
\psi^a = \Phi^a_i\, g^{ij}\,p_j ,\qquad a=1,\dots,k,
\end{equation}
that is, $\psi^a(q,p,z) = \Phi^a(\sharp_g(p))$.

Let $\mathfrak{D}^{l}$ be the distribution on $\PQ$ defined by
$$ \ann{(\mathfrak{D}^{l})} = ( \pi_{Q,\RR})^{*} \flat_{g}\big( \ann{\mathcal{M}}\big) = ( \pi_{Q,\RR})^{*}\ann{\mathcal{D}},$$
where $\pi_{Q,\RR}: \PQ \rightarrow Q$ is the natural projection. A local basis of $\ann{(\mathfrak{D}^{l})}$ is given by the pull-backs $\pi_{Q,\RR}^*\Phi^a$, which we still denote by $\Phi^a$. The quintuple $( \PQ, \eta_Q, H, \MR , \mathfrak{D}^{l})$ is a constrained contact Hamiltonian system \cite{primero,segundo}.

\begin{theorem}[\cite{segundo}]\label{ContNH37}
Let $H\in C^\infty(\PQ)$ and let $\mathcal{M} \subseteq T^{*}Q$ be as above. Let $X$ be a vector field on $\PQ$ satisfying
\begin{equation}\label{ContNH29}
        \flat_Q(X) - \dd H + \big(H + \Reeb_Q(H)\big)\eta_Q \in \ann{(\mathfrak{D}^{l})}, \qquad
        X_{\vert \MR} \in  \mathfrak{X}(\MR).
\end{equation}
Then the integral curves of $X$ are solutions of the \emph{constrained contact Hamiltonian equations}
\begin{equation}\label{ContNH36}
\begin{gathered}
\frac{\dd q^{i}}{\dd t} =   \pdv{H}{p_{i}},\qquad
 \frac{\dd p_{i}}{\dd t} =  - \pdv{H}{q^{i}}  -p_{i} \pdv{H}{z} - \lambda_a\Phi^a_i,\\
\frac{\dd z}{\dd t} =   p_{i} \pdv{H}{p_{i}}-H,\qquad
        \Phi^a_i\, g^{ij}p_j  = 0 ,
\end{gathered}
\end{equation}
where the Lagrange multipliers $\lambda_a$ are determined by the constraints.
\end{theorem}

The solution of \cref{ContNH29} is called the \emph{constrained Hamiltonian vector field} and is denoted by $X_{H, \mathcal{M}}$. From now on we consider constrained contact Hamiltonian systems $( \PQ, \eta_Q, H, \MR , \mathfrak{D}^{l})$, where $\mathcal{M}=\flat_g(\mathcal{D})$ and $H$ is given by \cref{ContNH14}.

The (local) vector fields
\begin{equation}
X_{a} = -\sharp_{Q} ( {\Phi}^{a}) =  \Phi^{a}_{i}  \frac{\partial}{\partial p_{i}}, \qquad a=1,\dots,k,
\end{equation}
form a local basis of the rank-$k$ subbundle $\orthL{\mathfrak{D}^{l}}=\sharp_Q\big(\ann{(\mathfrak{D}^l)}\big)$. Consider the $k\times k$ matrix
\begin{equation}\label{ContNH31}
\mathcal{C}_{ab} = X_{a} ( \psi^b) = \Phi^{a}_{i}\,g^{ij}\,\Phi^{b}_{j}.
\end{equation}
It is the Gram matrix of the independent $1$-forms $\Phi^1,\dots,\Phi^k$ with respect to the positive definite inverse metric. Hence it is symmetric and invertible, and its rank is $k=n-\rank\mathcal{D}$. We denote its inverse by $(\mathcal{C}^{ab})$.

\begin{proposition}\label{prop:wellposed}
Equation \cref{ContNH29} has a unique solution for every $H\in C^\infty(\PQ)$. Moreover,
\begin{equation}\label{ContNH30}
\orthL{\mathfrak{D}^{l}} \oplus T(\MR)= T_{\MR}(\PQ),
\end{equation}
where $T_{\MR}(\PQ)$ is the set of tangent vectors to $\PQ$ at points of $\MR$.
\end{proposition}
\begin{proof}
If $v=\mu^aX_a\in\orthL{\mathfrak{D}^l}$ is tangent to $\MR$, then $0=v(\psi^b)=\mu^a\mathcal{C}_{ab}$, so $\mu=0$ because $\mathcal{C}$ is invertible. Since $\rank \orthL{\mathfrak{D}^{l}}=k$ and $\dim(\MR)=2n+1-k$, we obtain \cref{ContNH30}. Existence and uniqueness then follow as in \cite{segundo}: $X$ must differ from $X_H$ by an element of $\orthL{\mathfrak{D}^{l}}$, and the tangency condition determines it uniquely.
\end{proof}

By \cref{ContNH30}, we have two complementary projectors
\begin{equation}\label{projectors2.2}
\mathcal{P}: T_{\MR}(\PQ) \rightarrow T (\MR),\qquad
\mathcal{Q} : T_{\MR}(\PQ) \rightarrow \orthL{\mathfrak{D}^{l}}.
\end{equation}
By uniqueness, $X_{H , \mathcal{M}}=\mathcal{P} \big( {X_{H}}_{\vert \MR} \big)$ \cite{segundo}. Since $X_H=\sharp_Q(\dd H)-(\Reeb_Q(H)+H)\Reeb_Q$ and $\Reeb_{Q}$ is tangent to $\MR$, on $\MR$ we have
$$X_{H, \mathcal{M}} = \mathcal{P}\big(\sharp_{Q}(\dd H)\big) - \big(\Reeb_{Q}(H) + H\big) \Reeb_{Q}.$$
This structure induces an almost Jacobi structure on $\MR$ \cite{segundo}. Note that the well-posedness of \cref{ContNH29} depends only on the distribution $\mathcal{D}$ (and the metric), not on the Hamiltonian $H$.

Let $\set{\Theta_{i}}$ be a local basis of $T(\MR)$. By \cref{ContNH30}, the restriction of any vector field $Y\in \mathfrak{X}(\PQ)$ to $\MR$ can be written as
$Y_{\vert \MR} = Y^{i}\Theta_{i} + \mu^{a}X_{a}$. Since $\Theta_i(\psi^b)=0$, we get $Y(\psi^b) = \mu^{a} \mathcal{C}_{ab}$, and therefore $\mu^{a} = \mathcal{C}^{ab}\, Y(\psi^b)$. Hence
\begin{align*}
\mathcal{Q} \big( Y_{\vert \MR} \big) &= \mathcal{C}^{ab}\, Y(\psi^b)\, X_{a},\\
\mathcal{P} \big( Y_{\vert \MR} \big) &= Y_{\vert \MR} -  \mathcal{C}^{ab}\, Y(\psi^b)\, X_{a},
\end{align*}
with
$Y(\psi^b)= Y(q^{i})\, \pdv{}{q^i}\big(\Phi^b_l g^{lm}\big)p_m+ Y(p_{i})\, \Phi^{b}_{l}\, g^{li}$.
In particular,
\begin{equation}\label{ContNH32}
X_{H, \mathcal{M}} = \left(X_{H}\right)_{\vert \MR} - \lambda_a X_{a},\qquad \lambda_a=\mathcal{C}^{ab}\,X_{H}(\psi^b),
\end{equation}
and the $\lambda_a$ are exactly the Lagrange multipliers in \cref{ContNH36}:
\begin{equation}\label{ContNH38}
    X_{H,\mathcal{M}} =\pdv{H}{p_i}\pdv{}{q^i}  -\left(\pdv{H}{q^i}  +p_{i} \pdv{H}{z}+ \lambda_a\Phi^a_i\right) \pdv{}{p_{i}}    + \left( p_{i} \pdv{H}{p_{i}}-H\right)\pdv{}{z}.
\end{equation}
Equivalently, $\mathcal{Q}\big((X_H)_{\vert\MR}\big)=\lambda_aX_a$. This vector encodes the reaction force.

Finally, $\orthL{\mathfrak{D}^{l}}$ consists of the vectors $v$ with $v(q^i)=0=v(z)$ and $v(p_i)=\mu_a\Phi^a_i$. Hence a function $f\in C^\infty(\PQ)$ satisfies the Chetaev condition (\cref{ContNH17}) if and only if
\begin{equation}\label{ContNH3}
 \Phi^{a}_{i}\, \pdv{f}{p_i} = 0\quad\text{on } \MR,\qquad a=1,\dots,k.
\end{equation}
In other words, the vector $\pdv{f}{p_i}\pdv{}{q^i}$, that is, the fibre derivative of $f$, belongs to $\mathcal{D}$. For instance, the Hamiltonian \cref{ContNH14} satisfies the Chetaev condition, since $\Phi^a_i\pdv{H}{p_i}=\Phi^a_i g^{ij}p_j=\psi^a$ vanishes on $\MR$.

\section{The dynamics of the observables}\label{sec:observables}

Let $( \PQ, \eta_Q, H, \MR , \mathfrak{D}^{l})$ be a constrained contact Hamiltonian system as in \cref{sec:contact_jacobi}. There are several equivalent ways of defining a nonholonomic bracket \cite{primero,segundo}. In this paper we use the \emph{contact Eden bracket}. The Riemannian metric induces the splittings
$$TQ = \mathcal{D}\oplus \mathcal{D}^{\perp_{g}},\qquad T^{*}Q = \mathcal{M}\oplus \ann{\mathcal{D}},\qquad \PQ = (\MR)\oplus \ann{\mathcal{D}},$$
the last one as vector bundles over $Q\times\RR$. Let
$$\gamma: \PQ \rightarrow \MR$$
be the corresponding projection along $\ann{\mathcal{D}}$. Locally,
\begin{equation}\label{eq:gammalocal}
\gamma ( q^{i}, p_{i} , z) = \big(q^{i}, \gamma^{l}_{i}(q)\,p_{l} , z \big),\qquad
\gamma^{l}_{i}=\delta^l_i-\mathcal{C}^{ab}\,\Phi^a_i\,\Phi^b_j\,g^{jl},
\end{equation}
that is, $\gamma(p)=p-\mathcal{C}^{ab}\psi^b(p)\,\Phi^a$. In particular, $(q,p,z) \in  \MR$ if and only if $p_{i} =  \gamma^{l}_{i}p_{l}$ for all $i$. The coefficients $\gamma^l_i$ depend only on $q$.

\begin{remark}\label{rem:indices}
The transpose of $\gamma$ acts on vectors by $v^l\mapsto\gamma^l_i v^i$. It is the $g$-orthogonal projection of $TQ$ onto $\mathcal{D}$. In particular, $v\in\mathcal{D}$ if and only if $\gamma^l_iv^i=v^l$. In general the matrix $(\gamma^l_i)$ is \emph{not} symmetric, so the position of the indices matters. For instance, for every $f\in C^\infty(\PQ)$, on $\MR$,
$$\pdv{(f\circ\gamma)}{p_i}=\gamma^{i}_{k}\,\pdv{f}{p_k},\qquad \pdv{(f\circ\gamma)}{z}=\pdv{f}{z},$$
$$\pdv{(f\circ\gamma)}{q^i}=\pdv{f}{q^i}+p_l\,\pdv{\gamma^l_k}{q^i}\,\pdv{f}{p_k}.$$
\end{remark}

We define the bracket
\begin{equation}\label{ContNH27}
\set{f,h}_{E} = \set{f \circ \gamma,h\circ \gamma}_{\vert \MR},\qquad f,h \in C^{\infty}(\MR).
\end{equation}
Following the spirit of \cite{eden1,eden2,EdenRevisited}, we call it the \emph{contact Eden bracket}. It coincides with the other known nonholonomic brackets (see \cite{primero,segundo} for the proof) and therefore inherits their geometric properties. For functions $f,h\in C^\infty(\PQ)$ we write $\set{f,h}_E:=\set{f_{\vert\MR},h_{\vert\MR}}_E=\set{f\circ\gamma,h\circ\gamma}_{\vert\MR}$. This bracket depends only on the restrictions of $f$ and $h$ to $\MR$.

\begin{theorem}[\cite{primero,segundo}]\label{ContNH11}
  The contact Eden bracket has the following properties.
  \begin{enumerate}
    \item Any function $h\in C^{\infty}(\PQ)$ that \emph{vanishes} on $\MR$ is a Casimir function, i.e.,
    $\set{f,h}_{E} = 0$ for all $f \in C^{\infty}(\PQ)$.
    \item The bracket provides the evolution of the observables, that is, on $\MR$,
    \begin{equation}\label{eq:evolutionE}
      X_{H , \mathcal{M}}(f) = \set{H,f}_{E} - f\, \Reeb_{Q} (H).
    \end{equation}
  \end{enumerate}
\end{theorem}

\begin{remark}
In particular, the functions $\psi^a$ defining $\MR$ are Casimir functions of the contact Eden bracket. By contrast, a function that is constant but \emph{not zero} on $\MR$ is not a Casimir function in general: by \cref{rem:constants}, $\set{f,c}_E=c\,\Reeb_Q(f\circ\gamma)$.
\end{remark}

When nonholonomic constraints are imposed, the dynamics of the observables is no longer given by the Hamiltonian flow, but by the modified vector field $X_{H,\mathcal{M}}$. This raises a natural question: \emph{are there observables whose evolution is not affected by the constraints?}

\begin{definition}[Holonomic observable]
A function $f \in C^{\infty}(\PQ)$ is a \emph{holonomic observable} if
$$X_{H, \mathcal{M}}( f ) = X_{H}( f )\qquad\text{on } \MR.$$
\end{definition}

The equality only makes sense on $\MR$, where the constrained dynamics is defined. A function is a holonomic observable if its evolution under the nonholonomic dynamics coincides with its evolution under the unconstrained dynamics. Holonomic observables thus single out the measurable quantities on which the constraints have no effect.

\begin{theorem}[\cite{segundo}]\label{ContNH10}
Let $(\alpha_{q},s)\in \MR$. Then
$ T \gamma( Z ) = \mathcal{P}( Z )$
for all $Z \in T_{(\alpha_{q} ,s)}(\PQ)$.
\end{theorem}
Consequently, $T\gamma \big( {X_{H}}_{\vert \MR} \big) = X_{H , \mathcal{M}}$.

\begin{proposition}\label{prop:fgamma}
For every $f\in C^\infty(\PQ)$, on $\MR$:
\begin{enumerate}[(i)]
\item $X_{H , \mathcal{M}}(f) = X_{H }(f \circ \gamma)$;
\item $\set{H,f}_{E} = \set{H,f \circ \gamma}$.
\end{enumerate}
\end{proposition}
\begin{proof}
(i) Since $\gamma$ is the identity on $\MR$, by \cref{ContNH10} we have $X_{H,\mathcal{M}}(f)=\dd f\big(T\gamma(X_H)\big)=\dd(f\circ\gamma)(X_H)$.
(ii) By \cref{ContNH11}, (i), \cref{genesteteorema23} and $f\circ\gamma=f$ on $\MR$,
\begin{align*}\set{H,f}_{E} &= X_{H , \mathcal{M}}(f) +f\, \Reeb_{Q} (H)\\ &= X_{H }(f \circ \gamma) + (f\circ\gamma)\, \Reeb_{Q} (H)= \set{H,f\circ \gamma}.\qedhere\end{align*}
\end{proof}

Thus, the evolution of an observable $f$ in the nonholonomic system is the evolution of the observable $f \circ \gamma$ in the unconstrained system:
\begin{equation}\label{ContNH21}
 X_{H , \mathcal{M}}(f) = X_{H }(f \circ \gamma) = \set{H,f \circ \gamma} - f\, \Reeb_{Q} ( H )\qquad\text{on } \MR,
\end{equation}
and therefore
\begin{equation}\label{ContNH22}
 X_{H , \mathcal{M}}(f) -X_{H}( f )= X_{H }(f \circ \gamma -f )= \set{H,f \circ \gamma} - \set{H,f }\qquad\text{on } \MR.
\end{equation}

\begin{lemma}\label{lemma:bracketholonomic}
A function $f \in C^{\infty}(\PQ)$ is a holonomic observable if and only if
$\set{H,f}_{E} = \set{H,f}$ on $\MR$.
\end{lemma}
\begin{proof}
It follows from \cref{eq:evolutionE} and \cref{genesteteorema23}.
\end{proof}

\begin{corollary}
If $f = f \circ \gamma$, then $f$ is a holonomic observable.
\end{corollary}

In other words, every observable that is invariant under $\gamma$ is holonomic. This condition is far from necessary; a much larger family is described in the next subsection.

\subsection{The Chetaev condition}

The Chetaev condition is usually imposed on the Hamiltonian function of a constrained Hamiltonian system in order to define the nonholonomic bracket \cite{segundo,CaLeMaDi98}. It is remarkable that the same condition appears here as a sufficient condition for an observable to be holonomic. Everything follows from the following identity.

\begin{lemma}\label{lemma:key}
For every $f\in C^\infty(\PQ)$, on $\MR$ we have
\begin{equation}\label{ContNH26}
\dd(f\circ\gamma)=\dd f\circ\mathcal{P},\qquad \dd(f-f\circ\gamma)=\dd f\circ\mathcal{Q}.
\end{equation}
\end{lemma}
\begin{proof}
Let $x\in\MR$ and $v\in T_x(\PQ)$. Since $\gamma(x)=x$, \cref{ContNH10} gives $\dd(f\circ\gamma)_x(v)=\dd f_x\big(T_x\gamma(v)\big)=\dd f_x(\mathcal{P}v)$. The second identity follows from $\mathcal{P}+\mathcal{Q}=\mathrm{id}$.
\end{proof}

\begin{theorem}\label{ContNH20}
A function $f \in C^{\infty}(\PQ)$ satisfies the Chetaev condition if and only if
\begin{equation}\label{ContNH9}
    (\dd f)_{\vert \MR} =  \big(\dd (f\circ \gamma)\big)_{\vert \MR}.
\end{equation}
\end{theorem}
\begin{proof}
By \cref{lemma:key}, \cref{ContNH9} holds if and only if $\dd f\circ\mathcal{Q}=0$ on $\MR$. Since $\mathcal{Q}$ is onto $\orthL{\mathfrak{D}^l}$, this means $(\dd f)_{\vert\MR}\in\ann{\big(\orthL{\mathfrak{D}^{l}}\big)}$, which is the Chetaev condition.
\end{proof}

\begin{remark}
In coordinates, \cref{ContNH9} means that the three identities of \cref{rem:indices} reduce to $\pdv{(f\circ\gamma)}{p_i}=\pdv{f}{p_i}$, $\pdv{(f\circ\gamma)}{z}=\pdv{f}{z}$ and $\pdv{(f\circ\gamma)}{q^i}=\pdv{f}{q^i}$. The first one is \cref{ContNH3}, since $\gamma^i_kv^k=v^i$ if and only if $v\in\mathcal{D}$. The third one follows from the first and the idempotency $\gamma\circ\gamma=\gamma$: differentiating $\gamma^l_m\gamma^m_k=\gamma^l_k$ with respect to $q^i$ and contracting with $p_l$ (where $\gamma^l_kp_l=p_k$ on $\MR$) and with $v^k=\pdv{f}{p_k}\in\mathcal{D}$ (where $\gamma^m_kv^k=v^m$), we obtain $p_l\,\pdv{\gamma^l_k}{q^i}\,v^k=0$.
\end{remark}

\begin{corollary}\label{ContNH19}
A function $f \in C^{\infty}(\PQ)$ satisfies the Chetaev condition if and only if
\begin{equation}\label{ContNH18}
    {X_{f}}_{\vert \MR}  = {X_{f \circ \gamma}}_{\vert \MR}.
\end{equation}
\end{corollary}
\begin{proof}
On $\MR$ we have $f-f\circ\gamma=0$ and, since $\Reeb_Q$ is tangent to $\MR$, $\Reeb_Q(f-f\circ\gamma)=\dd f(\mathcal{Q}\Reeb_Q)=0$. Hence, by \cref{ContNH33} and \cref{lemma:key},
\begin{equation}\label{eq:flatdifference}
\flat_Q\big(X_f-X_{f\circ\gamma}\big)=\dd(f-f\circ\gamma)=\dd f\circ\mathcal{Q}\qquad\text{on }\MR,
\end{equation}
which vanishes if and only if $f$ satisfies the Chetaev condition.
\end{proof}

Since $H$ satisfies the Chetaev condition, we have $\dd H=\dd(H\circ\gamma)$ and $X_H=X_{H\circ\gamma}$ on $\MR$.

\begin{theorem}\label{th:Chetaevholonomic}
Every function $f \in C^{\infty}(\PQ)$ satisfying the Chetaev condition is a holonomic observable.
\end{theorem}
\begin{proof}
On $\MR$, $X_{H,\mathcal{M}}(f)=\dd f(\mathcal{P}X_H)=X_H(f)-\dd f(\mathcal{Q}X_H)=X_H(f)$.
\end{proof}

\begin{corollary}
The coordinate functions $q^{i}$, the variable $z$ and, more generally, every function depending only on $(q^{i},z)$, such as the potential energy $V(q^{i},z)$, are holonomic observables.
\end{corollary}

\begin{corollary}\label{cor:energy}
The Hamiltonian function $H$ and the kinetic energy $\overline{T}$ are holonomic observables. In particular, the rate of dissipation of the energy is not affected by the constraints:
$$X_{H, \mathcal{M}}( H ) = X_{H}( H ) = - H\, \Reeb_{Q}( H ).$$
\end{corollary}

In general, the momenta $p_{i}$ do not satisfy the Chetaev condition: $p_i$ satisfies it if and only if $\Phi^a_i=0$ for all $a$. This is natural, since the reaction forces act on the momenta.

Let us denote by $C_{\mathcal{M}}^{\infty}(\PQ)$ the set of functions satisfying the Chetaev condition. Since the condition is linear in $\dd f$ and $\dd(fh)=f\,\dd h+h\,\dd f$, it is a subalgebra of $C^\infty(\PQ)$ containing the constants.

\begin{theorem}\label{th:Chetaevsubspace}
For any $f , h \in C_{\mathcal{M}}^{\infty}(\PQ)$, on $\MR$:
\begin{enumerate}[(i)]
    \item $ X_{H , \mathcal{M}}(f) = X_{H }(f)$ and $\set{H,f}_{E} = \set{H,f}$;
    \item $\set{f,h}_{E} = \set{f,h}$.
\end{enumerate}
\end{theorem}
\begin{proof}
(i) follows from \cref{th:Chetaevholonomic} and \cref{lemma:bracketholonomic}. For (ii), by \cref{eq:bracketXf}, \cref{ContNH20} and \cref{ContNH19}, on $\MR$,
\begin{align*}
 \set{f,h}_{E} &= \set{f \circ \gamma,h\circ \gamma}\\
 &= X_{f \circ \gamma}(h \circ \gamma) + (h\circ\gamma)\, \Reeb_{Q}( f\circ\gamma )\\
 &= \dd (h \circ \gamma)( X_{f \circ \gamma}) + h\, \dd(f\circ\gamma)(\Reeb_{Q})\\
 &= \dd h( X_{f}) + h\, \dd f(\Reeb_{Q})
 =  X_{f}(h) + h\, \Reeb_{Q}( f )
 = \set{f,h}. \qedhere
\end{align*}
\end{proof}

Thus, the evolution of the observables in $C_{\mathcal{M}}^{\infty}(\PQ)$ under the nonholonomic dynamics coincides with their evolution under the unconstrained dynamics. Moreover, on $C_{\mathcal{M}}^{\infty}(\PQ)$ the contact Eden bracket coincides with the canonical Jacobi bracket. In other words, \emph{for any nonholonomic mechanical contact system we have obtained a subalgebra of observables on which the dynamics is unconstrained.}

\subsection{Characterisation of the holonomic observables}

By \cref{ContNH22}, a function $f$ is a holonomic observable if and only if $X_H(f-f\circ\gamma)=0$ on $\MR$. This condition can be expressed in terms of the Hamiltonian vector field of $f$. By \cref{eq:flatdifference}, on $\MR$ we have $\flat_Q(X_f-X_{f\circ\gamma})(X_H)=X_H(f)-X_H(f\circ\gamma)$. On the other hand, for vector fields $A,B$,
$$\flat_Q(A)(B)=\dd\eta_Q(A,B)+\eta_Q(A)\eta_Q(B)=-\flat_Q(B)(A)+2\,\eta_Q(A)\,\eta_Q(B).$$
With $A=X_f-X_{f\circ\gamma}=X_{f-f\circ\gamma}$ and $B=X_H$, we have $\eta_Q(A)=f\circ\gamma-f=0$ on $\MR$, and $\flat_Q(X_H)(A)=A(H)$ on $\MR$. Hence:

\begin{proposition}\label{prop:XfH}
A function $f \in C^{\infty}(\PQ)$ is a holonomic observable if and only if
$X_{f}( H ) =  X_{f\circ \gamma}( H )$ on $\MR$, i.e., $X_{f} -  X_{f\circ \gamma} \in \Ker ( \dd H )$ along $\MR$.
\end{proposition}

The most transparent characterisation is given in terms of the reaction force.

\begin{theorem}\label{th:multipliers}
For every $f\in C^\infty(\PQ)$, on $\MR$,
\begin{equation}\label{eq:multipliers}
X_{H,\mathcal{M}}(f)-X_H(f)=-\dd f\big(\mathcal{Q}(X_H)\big)=-\lambda_a\,\Phi^a_i\,\pdv{f}{p_i},
\end{equation}
where $\lambda_a$ are the Lagrange multipliers in \cref{ContNH36}. Consequently, $f$ is a holonomic observable if and only if
$$\lambda_a\,\Phi^a_i\,\pdv{f}{p_i}=0\qquad\text{on }\MR,$$
that is, if and only if the reaction force does not act on $f$.
\end{theorem}
\begin{proof}
It follows from $X_{H,\mathcal{M}}=\mathcal{P}(X_H)=X_H-\mathcal{Q}(X_H)$ and $\mathcal{Q}(X_H)=\lambda_aX_a$ (see \cref{ContNH32}).
\end{proof}

The Chetaev condition \cref{ContNH3} requires $\Phi^a_i\pdv{f}{p_i}=0$ for every $a$. It is therefore the condition that makes $f$ holonomic \emph{whatever the values of the multipliers}, which explains \cref{th:Chetaevholonomic}. Conversely, we have the following.

\begin{proposition}\label{prop:k1}
Assume that $k=1$ and that the Lagrange multiplier $\lambda$ does not vanish on a dense subset of $\MR$. Then a function $f$ is a holonomic observable if and only if it satisfies the Chetaev condition.
\end{proposition}
\begin{proof}
By \cref{th:multipliers}, $\Phi_i\pdv{f}{p_i}=0$ on the dense set where $\lambda\neq0$, hence on $\MR$ by continuity.
\end{proof}

Using \cref{rem:indices}, one also obtains a local equation. Since $p_i\gamma^i_k=\gamma(p)_k=p_k$ on $\MR$, the term containing $\pdv{H}{z}$ cancels, and
$$X_H(f\circ\gamma-f)=\Big(\pdv{f}{p_i}-\gamma^{i}_{k}\pdv{f}{p_k}\Big)\pdv{H}{q^i}+p_l\,\pdv{\gamma^{l}_{k}}{q^i}\,\pdv{f}{p_k}\,\pdv{H}{p_i}\qquad\text{on }\MR.$$

We summarise these results as follows.

\begin{theorem}\label{th:characterization}
For a function $f \in C^{\infty}(\PQ)$, the following conditions are equivalent on $\MR$:
\begin{enumerate}[(i)]
    \item $f$ is a holonomic observable, i.e., $X_{H, \mathcal{M}}( f ) = X_{H}( f )$;
    \item $X_{H}(f- f \circ \gamma) = 0$;
    \item $\set{H,f}_E=\set{H,f}$, or equivalently $\set{H,f-f\circ \gamma} = 0$;
    \item $X_{f} -  X_{f\circ \gamma} \in \Ker ( \dd H )$;
    \item $\dd f\big(\mathcal{Q}(X_H)\big)=0$;
    \item $\lambda_a\,\Phi^a_i\,\pdv{f}{p_i}=0$;
    \item in local coordinates,
    \begin{equation}\label{ContNH24}
     \Big(\pdv{f}{p_i}  -\gamma^{i}_{k}\pdv{f}{p_k} \Big)\pdv{H}{q^i}+ p_l\,\pdv{\gamma^{l}_{k}}{q^{i}}\,\pdv{f}{p_k}\, \pdv{H}{p_{i}} = 0 .
    \end{equation}
\end{enumerate}
\end{theorem}

\begin{remark}\label{rem:constant}
Assume that $Q$ can be covered by coordinate systems in which both $H$ and $(\gamma^{i}_{j})$ do not depend on the positions, i.e., $\pdv{H}{q^{i}} = \pdv{\gamma^{k}_{l}}{q^{i}} = 0$. Then, by \cref{ContNH24}, every observable is holonomic and $X_{H, \mathcal{M}} = {X_{H}}_{\vert \MR}$. Note, however, that in this case $\mathcal{D}$ is spanned by constant vector fields in each chart, so it is integrable: the constraints are in fact \emph{holonomic}. The motion with initial conditions on $\MR$ never leaves it, and the constraints do not modify the dynamics. The converse is false: for the homogeneous Chaplygin sphere of \cref{sec:sphere} the constraints are nonholonomic, $\gamma$ depends on the positions, and still $X_{H,\mathcal{M}}={X_H}_{\vert\MR}$.
\end{remark}

\section{Structural results}\label{sec:structure}

Throughout this section we use the \emph{reaction force}
$$\Lambda=\lambda_a\,\Phi^a ,$$
which assigns to each $x=(q,p,z)\in\MR$ a covector $\Lambda(x)\in\ann{\mathcal{D}}_q$; here the $\lambda_a$ are the Lagrange multipliers of \cref{ContNH36}. By \cref{th:multipliers}, $f$ is a holonomic observable if and only if
\begin{equation}\label{eq:holpointwise}
\Big\langle \Lambda(x),\,\pdv{f}{p}(x)\Big\rangle=0\qquad\text{for all } x\in\MR ,
\end{equation}
where $\pdv{f}{p}(x)=\pdv{f}{p_i}(x)\pdv{}{q^i}\in T_qQ$ is the fibre derivative of $f$.

\subsection{Algebraic properties}

\begin{proposition}\label{prop:algebra}
Let $\mathrm{Hol}$ denote the set of holonomic observables.
\begin{enumerate}[(i)]
\item $C^\infty_{\mathcal{M}}(\PQ)\subseteq\mathrm{Hol}$, and both sets are subalgebras of $C^\infty(\PQ)$ for the pointwise product. They contain all the functions of $(q,z)$, which form a subalgebra closed under the Jacobi bracket: for $u,w\in C^\infty(Q\times\RR)$, $\set{u,w}=w\,\pdv{u}{z}-u\,\pdv{w}{z}$.
\item Every $f\in C^\infty(\MR)$ has a canonical extension satisfying the Chetaev condition, namely $f\circ\gamma$.
\item For vector fields $Y,W$ on $Q$, let $f_Y(q,p,z)=\langle p,Y(q)\rangle$. Then $\set{f_Y,f_W}=f_{[Y,W]}$. Moreover, $f_Y$ satisfies the Chetaev condition if and only if $Y$ is a section of $\mathcal{D}$. Consequently, the momenta of the sections of $\mathcal{D}$ are closed under the Jacobi bracket if and only if $\mathcal{D}$ is involutive, that is, if and only if the constraints are holonomic.
\item If $k\geq1$, the subalgebra $C^\infty_{\mathcal{M}}(\PQ)$ is not closed under the Jacobi bracket. Indeed, in local coordinates
\begin{equation}\label{eq:qiH}
\set{q^i,H}=-g^{ij}p_j-q^i\,\pdv{V}{z},
\end{equation}
and this function satisfies the Chetaev condition if and only if $\Phi^a_jg^{ji}=0$ for all $a$. This fails for some $i$, because $\sharp_g\Phi^a\neq0$.
\end{enumerate}
\end{proposition}
\begin{proof}
(i) The inclusion is \cref{th:Chetaevholonomic}. Both conditions, \cref{ContNH3} and \cref{eq:holpointwise}, are linear in $\dd f$, so they are preserved by products. The formula for $\set{u,w}$ follows from \cref{eq:bracketXf} and \cref{ContNH34}, since $u$ and $w$ do not depend on $p$.
(ii) For $x\in\MR$, $\dd(f\circ\gamma)_x\circ\mathcal{Q}=\dd f\circ T_x\gamma\circ\mathcal{Q}=0$, because $T_x\gamma=\mathcal{P}$ by \cref{ContNH10}.
(iii) Since $f_Y$ and $f_W$ do not depend on $z$, \cref{eq:bracketXf} and \cref{ContNH34} give $\set{f_Y,f_W}=\pdv{f_Y}{p_i}\pdv{f_W}{q^i}-\pdv{f_Y}{q^i}\pdv{f_W}{p_i}=\langle p,Y(W)-W(Y)\rangle$. The Chetaev condition for $f_Y$ reads $\Phi^a(Y)=0$ at every point of $Q$.
(iv) Formula \cref{eq:qiH} is a direct computation from \cref{eq:bracketXf}, and the fibre derivative of $\set{q^i,H}$ is $-g^{ij}\pdv{}{q^j}$.
\end{proof}

\begin{remark}
Statement (ii) shows that the Chetaev condition, and holonomy, are properties of the chosen \emph{ambient} observable, not of its restriction to $\MR$. The question addressed in this paper is whether a given physical quantity, defined on the whole phase space, such as a momentum or an angular momentum, evolves as in the free system.

The set $\mathrm{Hol}$ is not closed under the Jacobi bracket either. For the Chaplygin sleigh of \cref{sec:sleigh}, $\phi$ and $H$ are holonomic, but $\set{\phi,H}=-\overline{\phi}/J-\kappa\phi$ satisfies $X_{H,\mathcal{M}}(\set{\phi,H})-X_H(\set{\phi,H})=\lambda/J\neq0$.
\end{remark}

\subsection{Several constraints and the reaction-annihilator distribution}

For one constraint and a generically non-vanishing multiplier, holonomic observables are exactly the observables satisfying the Chetaev condition (\cref{prop:k1}). For $k\geq2$, condition \cref{eq:holpointwise} is a single linear equation, while the Chetaev condition imposes $k$ of them. The relevant object is the set of values taken by the reaction force.

\begin{proposition}\label{prop:lambdaformula}
Let $\nabla$ be the Levi-Civita connection of $g$ and $v=\sharp_g(p)\in\mathcal{D}_q$. At $(q,p,z)\in\MR$,
\begin{equation}\label{eq:lambdaformula}
\lambda_a=\mathcal{C}^{ab}\Big[(\nabla_v\Phi^b)(v)-\Phi^b\big(\operatorname{grad}_g V(\cdot,z)\big)(q)\Big].
\end{equation}
In particular, the multipliers do not depend on $\pdv{V}{z}$. The contact dissipation enters the reaction force only through the dependence of $\operatorname{grad}_gV$ on $z$.
\end{proposition}
\begin{proof}
In terms of $v=\sharp_g(p)$, the unconstrained equations \cref{ContNH35} for $H$ given by \cref{ContNH14} read $\nabla_{\dot q}\dot q=-\operatorname{grad}_gV-\pdv{V}{z}\,\dot q$. Since $\psi^b=\Phi^b(v)$, we obtain
$$X_H(\psi^b)=(\nabla_v\Phi^b)(v)+\Phi^b(\nabla_vv)=(\nabla_v\Phi^b)(v)-\Phi^b(\operatorname{grad}_gV)-\pdv{V}{z}\,\psi^b .$$
The last term vanishes on $\MR$, and the result follows from \cref{ContNH32}.
\end{proof}

\begin{definition}
For $q\in Q$, the \emph{contact reaction set} is
$\mathfrak{R}_q=\set{\Lambda(q,p,z)\mid (q,p,z)\in\MR}\subseteq\ann{\mathcal{D}}_q$.
The \emph{contact reaction-annihilator distribution} $\mathfrak{R}^\circ$ is the (generalised) distribution whose fibre $\mathfrak{R}^\circ_q\subseteq T_qQ$ is the annihilator of $\mathfrak{R}_q$. Note that $\mathcal{D}_q\subseteq\mathfrak{R}^\circ_q$.
\end{definition}

By \cref{eq:lambdaformula}, $\mathfrak{R}_q$ is obtained by letting $v$ range over $\mathcal{D}_q$ and $z$ over $\RR$ in
$\mathcal{C}^{ab}\big[(\nabla_v\Phi^b)(v)-\Phi^b(\operatorname{grad}_gV(\cdot,z))\big]\Phi^a$.

\begin{theorem}\label{th:momentumtype}
Let $f=\langle p,Y(q)\rangle+u(q,z)$ be an observable of momentum type, where $Y$ is a vector field on $Q$ and $u\in C^\infty(Q\times\RR)$. Then:
\begin{enumerate}[(i)]
\item $f$ satisfies the Chetaev condition if and only if $Y$ is a section of $\mathcal{D}$;
\item $f$ is a holonomic observable if and only if $Y$ is a section of $\mathfrak{R}^\circ$.
\end{enumerate}
Consequently, if $\mathfrak{R}_q$ spans $\ann{\mathcal{D}}_q$ for every $q$, then an observable of momentum type is holonomic if and only if it satisfies the Chetaev condition. Otherwise, the sections of $\mathfrak{R}^\circ$ that are not sections of $\mathcal{D}$ give holonomic observables that do not satisfy the Chetaev condition.
\end{theorem}
\begin{proof}
The fibre derivative of $f$ at $(q,p,z)$ is $Y(q)$, so both statements follow from \cref{ContNH3} and \cref{eq:holpointwise}.
\end{proof}

\begin{remark}\label{rem:FRS}
In the conservative symplectic case, the distribution $\mathfrak{R}^\circ$ was introduced by Fassò, Ramos and Sansonetto \cite{FRS2007} (see also \cite{FGS2008}) as the \emph{reaction-annihilator distribution}. They proved that it characterises the first integrals linear in the velocities, which extends the classical nonholonomic Noether theorem for horizontal symmetries \cite{BKMM,Sniatycki1998}. \Cref{th:momentumtype} is the contact counterpart of this construction, formulated for the evolution of observables rather than for first integrals.

Two features are specific to the contact setting. First, by \cref{prop:lambdaformula}, if $V(q,z)=U(q)+\varphi(z)$, then $\mathfrak{R}^\circ$ coincides with the reaction-annihilator distribution of the conservative system with potential $U$: a dissipation that does not depend on the position does not change the holonomic observables of momentum type. Second, if $\operatorname{grad}_gV$ depends on $z$, the reaction set $\mathfrak{R}_q$ collects the values of the reaction force for all values of $z$. It may therefore be strictly larger than in the conservative case, so fewer observables are holonomic. This happens in the example of \cref{sec:heterogeneous}, where the dependence on $z$ is essential.
\end{remark}

\section{Dissipated quantities and a Noether theorem}\label{sec:noether}

For contact Hamiltonian systems, energy is not conserved, and the natural replacement of conserved quantities are \emph{dissipated quantities} \cite{deLeon2020b,Gaset2019}. Since all of them are dissipated at the same rate, quotients of dissipated quantities are conserved quantities \cite{deLeon2020b,Gaset2019}. A function $f$ is a dissipated quantity of $X_H$ if $X_H(f)=-\Reeb_Q(H)\,f$, and a conserved quantity if $X_H(f)=0$. By \cref{genesteteorema23}, $f$ is a dissipated quantity if and only if $\set{H,f}=0$. Accordingly, we say that $f$ is a \emph{nonholonomic dissipated quantity} (resp.\ \emph{nonholonomic conserved quantity}) if $X_{H,\mathcal{M}}(f)=-\Reeb_Q(H)\,f$ (resp.\ $X_{H,\mathcal{M}}(f)=0$) on $\MR$. By \cref{eq:evolutionE}, $f$ is a nonholonomic dissipated quantity if and only if $\set{H,f}_E=0$.

\begin{proposition}\label{prop:dissipated}
\begin{enumerate}[(i)]
\item The Hamiltonian $H$ is a nonholonomic dissipated quantity.
\item If $f$ and $h$ are nonholonomic dissipated quantities, then $f/h$ is a nonholonomic conserved quantity on the open set where $h\neq0$.
\item A holonomic observable $f$ is a nonholonomic dissipated (resp.\ conserved) quantity if and only if $\set{H,f}=0$ (resp.\ $X_H(f)=0$) on $\MR$. In particular, every dissipated quantity of the free system that satisfies the Chetaev condition is a nonholonomic dissipated quantity.
\end{enumerate}
\end{proposition}
\begin{proof}
(i) $H$ satisfies the Chetaev condition, and $X_H(H)=-\Reeb_Q(H)H$. (ii) $X_{H,\mathcal{M}}(f/h)=\big(X_{H,\mathcal{M}}(f)\,h-f\,X_{H,\mathcal{M}}(h)\big)/h^2=0$. (iii) follows from the definitions and \cref{lemma:bracketholonomic}.
\end{proof}

For a vector field $Y$ on $Q$, let $Y^{T^*}=Y^i\pdv{}{q^i}-p_k\pdv{Y^k}{q^i}\pdv{}{p_i}$ be its cotangent lift, extended to $\PQ$ trivially in the $z$-direction. A direct computation gives $Y^{T^*}(\overline{T})=-\frac12(\mathcal{L}_Yg)(v,v)$ with $v=\sharp_g(p)$, so that
\begin{equation}\label{eq:YTH}
Y^{T^*}(H)=-\tfrac12(\mathcal{L}_Yg)(v,v)+Y(V).
\end{equation}

\begin{theorem}[Nonholonomic contact Noether theorem]\label{th:noether}
Let $Y$ be a vector field on $Q$ and $f_Y=\langle p,Y\rangle$. On $\MR$,
\begin{equation}\label{eq:noether}
X_{H,\mathcal{M}}(f_Y)=-\Reeb_Q(H)\,f_Y-Y^{T^*}(H)-\Lambda(Y).
\end{equation}
Consequently, any two of the following conditions imply the third:
\begin{enumerate}[(a)]
\item $Y^{T^*}(H)=0$ on $\MR$, i.e., $(\mathcal{L}_Yg)(v,v)=0$ for all $v\in\mathcal{D}$ and $Y(V)=0$;
\item $Y$ is a section of the contact reaction-annihilator distribution $\mathfrak{R}^\circ$;
\item $f_Y$ is a nonholonomic dissipated quantity.
\end{enumerate}
In particular, if $Y$ is a section of $\mathcal{D}$ satisfying (a), then $f_Y$ decays at the same rate as the energy:
$X_{H,\mathcal{M}}(f_Y)=-\pdv{V}{z}\,f_Y$. If $f_{Y_1},f_{Y_2}$ are two such momenta, then $f_{Y_1}/f_{Y_2}$ and $f_{Y_1}/H$ are nonholonomic conserved quantities.
\end{theorem}
\begin{proof}
Since $f_Y$ does not depend on $z$, \cref{ContNH34} gives $$X_H(f_Y)=\pdv{H}{p_i}\,p_k\pdv{Y^k}{q^i}-Y^i\pdv{H}{q^i}-\pdv{H}{z}f_Y=-Y^{T^*}(H)-\Reeb_Q(H)f_Y.$$ Formula \cref{eq:noether} then follows from \cref{eq:multipliers}, because the fibre derivative of $f_Y$ is $Y$. The equivalences follow from \cref{eq:noether}. For (a), the quadratic and the $v$-independent parts of \cref{eq:YTH} vanish separately, since $\MR$ is invariant under $p\mapsto tp$. For (b), note that (a) and (c) imply $\Lambda(x)(Y)=0$ for all $x$ over $q$. The last statement follows from \cref{prop:dissipated}.
\end{proof}

When $\pdv{V}{z}=0$, \cref{th:noether} reduces to the nonholonomic Noether theorem of \cite{FRS2007}: dissipated quantities become first integrals. In the contact case, the horizontal momenta associated with symmetries are not conserved. However, they are dissipated at exactly the same rate as the energy, and their quotients are genuine first integrals of the dissipative nonholonomic system.

\section{The algebraic picture}\label{sec:algebraic}

In this section we describe the objects of the previous sections in the algebraic language of Jacobi algebras, following the approach of \cite{IbLeMa1997} to the reduction of Jacobi manifolds (see also \cite{Grabowski1992,GLMV1994}). Choosing a submanifold amounts to choosing an ideal of the algebra of functions, and passing to a quotient amounts to choosing a subalgebra. The nonholonomic dynamics fits this scheme only partially, and the obstruction is precisely what makes the contact Eden bracket an almost Jacobi bracket.

\subsection{The Jacobi algebra and its distinguished subalgebras}

Let $\mathcal{A}=C^\infty(\PQ)$. Recall \cite{Lichnerowicz1978,Kirillov1976,Grabowski1992} that a \emph{Jacobi algebra} is an associative commutative unital algebra equipped with a Lie bracket which is a skew-symmetric bidifferential operator of order one. In geometric terms, the bracket has the form $[f,g]=\Lambda(\dd f,\dd g)+f\,E(g)-g\,E(f)$ for a Jacobi pair $(\Lambda,E)$. The contact bracket \cref{ContNH15} makes $(\mathcal{A},\cdot,\set{\cdot,\cdot})$ a Jacobi algebra with $E=-\Reeb_Q$. The bracket is not a derivation in each argument; instead,
\begin{equation}\label{eq:Leibnizdefect}
\set{f,gh}=g\set{f,h}+h\set{f,g}-gh\,\Reeb_Q(f).
\end{equation}

\begin{proposition}\label{prop:AX}
The subalgebra $\mathcal{A}_{\Reeb}=\set{f\in\mathcal{A}\mid\Reeb_Q(f)=0}=\pi^*C^\infty(T^*Q)$ of functions independent of $z$ is the centraliser of the constants. It is a Poisson subalgebra, and on it the contact bracket is the canonical Poisson bracket of $T^*Q$.
\end{proposition}
\begin{proof}
$\set{1,f}=-\Reeb_Q(f)$ by \cref{rem:constants}. For $f,g\in\mathcal{A}_\Reeb$, the terms in $\Reeb_Q$ disappear from \cref{ContNH15} and $\set{f,g}=\pdv{f}{p_i}\pdv{g}{q^i}-\pdv{f}{q^i}\pdv{g}{p_i}$. This is the general fact that the centraliser of the unit of a Jacobi algebra is a Poisson algebra \cite[Cor.~1]{IbLeMa1997}.
\end{proof}

The symplectic nonholonomic theory lives entirely in $\mathcal{A}_\Reeb$. Everything that leaves $\mathcal{A}_\Reeb$ is specific to the contact setting.

\subsection{The constraint ideal and its normaliser}

Let
$$\mathcal{J}=\set{f\in\mathcal{A}\mid f_{\vert\MR}=0}$$
be the ideal of \emph{constraint functions}. It is locally generated by $\psi^1,\dots,\psi^k$, and $\mathcal{A}/\mathcal{J}\cong C^\infty(\MR)$. Since the $\psi^a$ do not depend on $z$, $\Reeb_Q(\mathcal{J})\subseteq\mathcal{J}$, so $\mathcal{J}$ is invariant under the vector field $E=-\Reeb_Q$ of the Jacobi structure. This is the hypothesis of the reduction theorem of \cite{IbLeMa1997}. Hence the normaliser
$$\mathcal{N}=\set{f\in\mathcal{A}\mid\set{f,\mathcal{J}}\subseteq\mathcal{J}}$$
of first-class functions (those whose Hamiltonian vector field is tangent to $\MR$) is a Lie subalgebra and an associative subalgebra of $\mathcal{A}$. Moreover, $\mathcal{N}\cap\mathcal{J}$ is an ideal of $\mathcal{N}$ for both structures, and the reduced Jacobi algebra
$$\mathcal{A}_{\mathcal{J}}=\mathcal{N}/(\mathcal{N}\cap\mathcal{J})\ \subseteq\ \mathcal{A}/\mathcal{J}$$
is well defined \cite[Thm.~3]{IbLeMa1997}. In nonholonomic mechanics, however, $\MR$ is not coisotropic. Writing $\psi^a=\langle p,Y_a\rangle$ with $Y_a=\sharp_g\Phi^a$, \cref{prop:algebra}(iii) gives $\set{\psi^a,\psi^b}=\langle p,[Y_a,Y_b]\rangle$, which does not vanish on $\MR$ in general. Thus $\mathcal{J}\not\subseteq\mathcal{N}$. More importantly, the reduced Jacobi algebra is too small.

\begin{proposition}\label{prop:qnotinN}
If $(\sharp_g\Phi^a)^i\neq0$ at some point for some $a$, then the class of $q^i$ in $\mathcal{A}/\mathcal{J}$ does not belong to $\mathcal{A}_{\mathcal{J}}$.
\end{proposition}
\begin{proof}
Suppose that $q^i=n+j$ with $n\in\mathcal{N}$ and $j\in\mathcal{J}$. Then $X_{q^i}(\psi^a)=X_j(\psi^a)$ on $\MR$. Writing $j=\mu_b\psi^b$ modulo functions vanishing to second order, we get $X_j(\psi^a)=\mu_b\set{\psi^b,\psi^a}=\mu_b\langle p,[Y_b,Y_a]\rangle$ on $\MR$, which vanishes on the zero section $p=0$. However, $X_{q^i}(\psi^a)=-\pdv{\psi^a}{p_i}=-(\sharp_g\Phi^a)^i$ does not depend on $p$, a contradiction.
\end{proof}

Thus the algebraic reduction of \cite{IbLeMa1997} by the constraint ideal yields a genuine Jacobi algebra, but it loses the configuration observables. The nonholonomic bracket keeps the whole quotient $\mathcal{A}/\mathcal{J}$ at the price of the Jacobi identity.

\subsection{The splitting defined by $\gamma$ and the contact Eden bracket}

The projection $\gamma$ provides a canonical splitting of the short exact sequence of associative algebras
$$0\longrightarrow\mathcal{J}\longrightarrow\mathcal{A}\longrightarrow\mathcal{A}/\mathcal{J}\longrightarrow0 .$$
Let $\Pi:\mathcal{A}\to\mathcal{A}$, $\Pi(f)=f\circ\gamma$, and $\mathcal{A}_\gamma=\Pi(\mathcal{A})=\set{f\mid f=f\circ\gamma}$.

\begin{proposition}\label{prop:splitting}
\begin{enumerate}[(i)]
\item $\Pi$ is an algebra endomorphism and a projector with $\ker\Pi=\mathcal{J}$. Hence $\mathcal{A}_\gamma$ is an associative subalgebra, $\mathcal{A}=\mathcal{A}_\gamma\oplus\mathcal{J}$, and $\mathcal{A}_\gamma\cong\mathcal{A}/\mathcal{J}\cong C^\infty(\MR)$.
\item Under this isomorphism, the contact Eden bracket is the projection of the Jacobi bracket:
$$\set{a,b}_E=\Pi\set{a,b},\qquad a,b\in\mathcal{A}_\gamma .$$
It is skew-symmetric and a bidifferential operator of order one, so $(\mathcal{A}_\gamma,\cdot,\set{\cdot,\cdot}_E)$ is an \emph{almost Jacobi algebra}: it satisfies all the axioms of a Jacobi algebra except the Jacobi identity.
\item For $a,b\in\mathcal{A}_\gamma$, write $\set{a,b}=\set{a,b}_E+j(a,b)$ with $j(a,b)\in\mathcal{J}$. Then
\begin{equation}\label{eq:Jacobiator}
\sum_{\mathrm{cyclic}}\set{\set{a,b}_E,c}_E=-\Pi\Big(\sum_{\mathrm{cyclic}}X_{j(a,b)}(c)\Big),
\end{equation}
which depends only on the differentials $\dd j(a,b)$ along $\MR$. In particular, $\mathcal{A}_\gamma$ is a Lie subalgebra of $\mathcal{A}$ only if the contact Eden bracket satisfies the Jacobi identity.
\end{enumerate}
\end{proposition}
\begin{proof}
(i) $\gamma$ is a retraction onto $\MR$, so $\Pi^2=\Pi$, and $\Pi f=0$ if and only if $f$ vanishes on $\MR$. (ii) follows from \cref{ContNH27}, since $\set{a,b}_E$ is determined by its values on $\MR$. (iii) Apply $\Pi$ to the Jacobi identity in $\mathcal{A}$ and use $\Pi\set{\set{a,b}_E,c}=\set{\set{a,b}_E,c}_E$. For $j\in\mathcal{J}$, on $\MR$ we have $j=0$ and $\Reeb_Q(j)=0$, so $\set{j,c}=X_j(c)$ there, and $\flat_Q(X_j)=\dd j$ on $\MR$.
\end{proof}

\subsection{Derivations: reaction forces and reduced dynamics}

Following \cite[\S3.1]{IbLeMa1997}, dynamical systems are derivations. Three of them appear in the nonholonomic problem.
\begin{enumerate}[(a)]
\item The \emph{free dynamics} $X_H$. It is a derivation of $(\mathcal{A},\cdot)$, but not of the Jacobi bracket unless $\Reeb_Q(H)=0$: a Hamiltonian vector field is a Jacobi derivation if and only if its Hamiltonian is basic \cite[Prop.~4]{IbLeMa1997}. Dissipation thus breaks the automorphism property of the dynamics, which is a purely contact phenomenon. Moreover, $X_H(\mathcal{J})\not\subseteq\mathcal{J}$ in general.
\item The \emph{reaction derivations}. Let $\mathfrak{D}$ be the $\mathcal{A}$-module of derivations generated by $X_a=\Phi^a_i\pdv{}{p_i}$, i.e., $\mathfrak{D}=\Gamma(\orthL{\mathfrak{D}^l})$. These derivations are not Hamiltonian: $X_a=X_f$ would force $f=-\eta_Q(X_a)=0$. This is the algebraic difference with Dirac's theory of second-class constraints, where the complement of $T(\MR)$ is spanned by the \emph{inner} derivations $\set{\psi^a,\cdot}$ and the resulting Dirac bracket is a Lie bracket \cite{IbLeMa}. The \emph{reaction derivation} of $H$ is $Z_H=\lambda_aX_a\in\mathfrak{D}$, with $\lambda_a=\mathcal{C}^{ab}X_H(\psi^b)$ defined on the whole of $\PQ$.
\item The \emph{constrained dynamics} $\widetilde X=X_H-Z_H$. It satisfies $\widetilde X(\psi^b)=X_H(\psi^b)-\lambda_a\mathcal{C}_{ab}=0$, hence $\widetilde X(\mathcal{J})\subseteq\mathcal{J}$. In the terminology of \cite{IbLeMa1997}, it induces a reduced derivation on $\mathcal{A}/\mathcal{J}$, which is precisely $X_{H,\mathcal{M}}$.
\end{enumerate}

\subsection{Ideals and subalgebras of observables}

Let $\mathcal{J}^{(2)}=\set{h\in\mathcal{J}\mid(\dd h)_{\vert\MR}=0}$ be the ideal of functions vanishing to second order on $\MR$ (locally, $\mathcal{J}^{(2)}=\mathcal{J}^2$ by Hadamard's lemma), and let
$$\mathcal{J}_H=\set{h\in\mathcal{J}\mid X_H(h)\in\mathcal{J}}=\set{h\in\mathcal{J}\mid\set{H,h}\in\mathcal{J}} .$$

\begin{theorem}\label{th:algebraic}
\begin{enumerate}[(i)]
\item $\mathcal{J}^{(2)}\subseteq\mathcal{J}_H\subseteq\mathcal{J}$ are ideals of $(\mathcal{A},\cdot)$.
\item The Chetaev subalgebra is
$$C^\infty_\mathcal{M}(\PQ)=\set{f\mid\mathfrak{D}(f)\subseteq\mathcal{J}}=\mathcal{A}_\gamma\oplus\mathcal{J}^{(2)} .$$
\item The set of holonomic observables is
$$\mathrm{Hol}=\set{f\mid Z_H(f)\in\mathcal{J}}=\mathcal{A}_\gamma\oplus\mathcal{J}_H .$$
\item Locally, $\mathcal{J}_H/\mathcal{J}^{(2)}\cong\set{(\mu_a)\in C^\infty(\MR)^k\mid\mu_a\,\mathcal{C}_{ab}\,\lambda_b=0}$, via $h=\mu_a\psi^a$ modulo $\mathcal{J}^{(2)}$. In particular, if $k=1$ and $\lambda\neq0$ on a dense subset of $\MR$, then $\mathcal{J}_H=\mathcal{J}^{(2)}$ and $\mathrm{Hol}=C^\infty_\mathcal{M}(\PQ)$.
\end{enumerate}
\end{theorem}
\begin{proof}
(i) If $h\in\mathcal{J}_H$ and $a\in\mathcal{A}$, then $X_H(ah)=X_H(a)h+aX_H(h)\in\mathcal{J}$. If $h\in\mathcal{J}^{(2)}$, then $X_H(h)=\dd h(X_H)$ vanishes on $\MR$. The second description of $\mathcal{J}_H$ follows from $\set{H,h}=X_H(h)+h\,\Reeb_Q(H)$.
(ii) On $\MR$, $X_a(f)=\Phi^a_i\pdv{f}{p_i}$, which gives the first equality by \cref{ContNH3}. Every $f$ decomposes uniquely as $f=\Pi f+(f-\Pi f)$, and by \cref{ContNH20} $f$ satisfies the Chetaev condition if and only if $f-\Pi f\in\mathcal{J}^{(2)}$.
(iii) The first equality is \cref{th:multipliers}. For the second, $\Pi f$ is always holonomic, and $h=f-\Pi f\in\mathcal{J}$ is holonomic if and only if $X_H(h)=0$ on $\MR$, because $X_{H,\mathcal{M}}(h)=0$.
(iv) On $\MR$, $X_H(\mu_a\psi^a)=\mu_aX_H(\psi^a)=\mu_a\mathcal{C}_{ab}\lambda_b$, by \cref{ContNH32}.
\end{proof}

\subsection{Conserved and dissipated quantities}

\begin{proposition}\label{prop:centralizer}
\begin{enumerate}[(i)]
\item The dissipated quantities form the centraliser $\mathcal{Z}(H)=\set{f\mid\set{H,f}=0}$ of $H$. It is a Lie subalgebra of $\mathcal{A}$, but not an associative subalgebra: if $f,g\in\mathcal{Z}(H)$, then $\set{H,fg}=-fg\,\Reeb_Q(H)$.
\item The conserved quantities form $\ker X_H$, which is an associative subalgebra of $\mathcal{A}$. It is not a Lie subalgebra in general, since $X_H$ is not a Jacobi derivation when $\Reeb_Q(H)\neq0$.
\item The two notions are related by the quotient map: $f,h\in\mathcal{Z}(H)$ implies $f/h\in\ker X_H$ where $h\neq0$.
\end{enumerate}
The nonholonomic analogues are obtained by replacing $X_H$ by $\widetilde X$ and $\set{H,\cdot}$ by $\set{H,\cdot}_E$ modulo $\mathcal{J}$. On $\mathrm{Hol}$ they coincide with the free ones modulo $\mathcal{J}$ (\cref{prop:dissipated}).
\end{proposition}
\begin{proof}
(i) Use the Jacobi identity and \cref{eq:Leibnizdefect}. (ii) $X_H$ is a derivation of the product. (iii) This is \cref{prop:dissipated}(ii).
\end{proof}

\Cref{tab:algebras} summarises the algebraic structures that appear in the paper. In the symplectic case ($\mathcal{A}=\mathcal{A}_\Reeb$, $\Reeb_Q(H)=0$), $X_H$ is a Poisson derivation, so both $\mathcal{Z}(H)$ and $\ker X_H$ are associative and Lie subalgebras, and they coincide. The splitting between dissipated and conserved quantities, and the failure of $X_H$ to be a Jacobi derivation, are specific to the contact case.

\begin{table}[h]
\centering
\footnotesize
\renewcommand{\arraystretch}{1.25}
\begin{tabular}{p{2.1cm}p{3.7cm}p{3.6cm}}
\hline
Object & Definition & Structure\\
\hline
$\mathcal{A}$ & $C^\infty(\PQ)$ & Jacobi algebra\\
$\mathcal{A}_\Reeb$ & $\Reeb_Q(f)=0$ & Poisson subalgebra\\
$\mathcal{J}$ & $f_{\vert\MR}=0$ & $\Reeb$-invariant ideal\\
$\mathcal{J}^{(2)}\subseteq\mathcal{J}_H$ & $\dd f_{\vert\MR}=0$; $X_H f\in\mathcal{J}$ & ideals of $(\mathcal{A},\cdot)$\\
$\mathcal{N}$ & $\set{f,\mathcal{J}}\subseteq\mathcal{J}$ & Lie and assoc.\ subalgebra\\
$\mathcal{A}_\mathcal{J}$ & $\mathcal{N}/(\mathcal{N}\cap\mathcal{J})$ & Jacobi algebra, misses $q^i$\\
$\mathcal{A}_\gamma$ & $f=f\circ\gamma$ & assoc.\ subalgebra; almost Jacobi with $\set{\cdot,\cdot}_E$\\
$C^\infty_\mathcal{M}$ & $\mathcal{A}_\gamma\oplus\mathcal{J}^{(2)}$ & assoc., not Lie\\
$\mathrm{Hol}$ & $\mathcal{A}_\gamma\oplus\mathcal{J}_H$ & assoc., not Lie\\
$\mathcal{Z}(H)$ & $\set{H,f}=0$ & Lie, not assoc.\\
$\ker X_H$ & $X_H(f)=0$ & assoc., not Lie\\
$\mathfrak{D}$ & $\langle X_a\rangle_{\mathcal{A}}$ & module of non-inner derivations\\
\hline
\end{tabular}
\caption{Algebraic structures associated with a nonholonomic contact system.}
\label{tab:algebras}
\end{table}

\section{Examples}\label{sec:examples}

\subsection{The Chaplygin sleigh}\label{sec:sleigh}

In this section we consider a model of the Chaplygin sleigh with homogeneous and isotropic linear friction. Comprehensive studies of the Chaplygin sleigh can be found in \cite{Chaplygin1949,Neimark1972,MOSHCHUK1987,BLOCH1}. Its nonholonomic nature was analysed in \cite{deLeon1996d}, and its contact nonholonomic brackets were described in \cite{primero,segundo}.

\begin{figure}[h!]
    \centering
    \includegraphics[width=8cm]{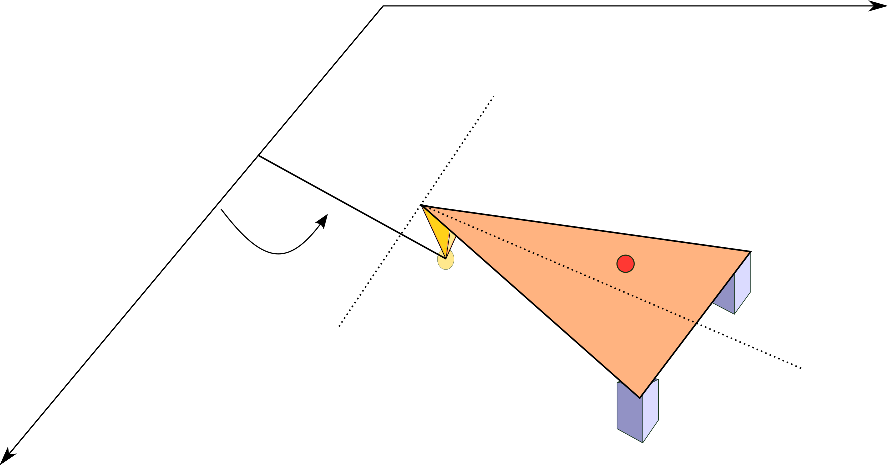}
    \caption{The Chaplygin sleigh: $(x,y)$ is the centre of mass, $\phi$ the orientation and $a$ the distance from the contact point to the centre of mass.}
    \label{fig:sleigh}
\end{figure}

The configuration space is $Q = \RR^2 \times S^1$, where $(x, y)$ are the coordinates of the centre of mass of the sleigh and $\phi$ is its orientation angle. Units are chosen so that the mass of the sleigh is $1$. We denote by $J$ the moment of inertia with respect to the centre of mass and by $a$ the distance from the contact point of the sleigh to the centre of mass (\cref{fig:sleigh}). To account for friction with the medium, we add the term $\kappa z$, where $\kappa>0$ is the friction coefficient \cite{CCM2018,Bravetti2017,Goldstein2006}. The Lagrangian of the system is
\begin{equation}
    L=\frac{1}{2} \left( \dot{x}^{2} + \dot{y}^{2} + J \dot{\phi}^{2}\right) - \kappa z .
\end{equation}
The corresponding Herglotz equations are $\ddot x=-\kappa\dot x$, $\ddot y=-\kappa\dot y$, $\ddot\phi=-\kappa\dot\phi$ in the absence of constraints, so the term $-\kappa z$ in $L$ (equivalently, $+\kappa z$ in $H$) produces damping.

The Lagrangian $L$ is of mechanical type, with Riemannian metric
$$g = \dd x^{2} + \dd y^{2} + J\, \dd \phi^{2}.$$
The constraint, which forbids lateral sliding of the contact point, is given by the regular distribution
$$\mathcal{D} = \left\langle \frac{\partial}{\partial x} - \frac{\sin{\phi}}{a}\frac{\partial}{\partial \phi},\ \frac{\partial}{\partial y} + \frac{\cos{\phi}}{a}\frac{\partial}{\partial \phi} \right\rangle,$$
$$\ann{\mathcal{D}} = \left\langle \Phi=\frac{\sin{\phi}}{a} \dd x - \frac{\cos{\phi}}{a} \dd y + \dd \phi\right\rangle,$$
so $k=1$. Then:
\begin{enumerate}[(i)]
    \item $\mathcal{D}^{\perp_{g}} = \left\langle J\frac{\sin{\phi}}{a}\frac{\partial}{\partial x} - J\frac{\cos{\phi}}{a}\frac{\partial}{\partial y} + \frac{\partial}{\partial \phi} \right\rangle$;
    \item $\mathcal{M} = \flat_{g} ( \mathcal{D}) = \left\langle \dd x - J\frac{\sin{\phi}}{a} \dd \phi,\ \dd y + J\frac{\cos{\phi}}{a} \dd \phi\right\rangle$;
    \item denoting by $(x,y,\phi,\overline{x}, \overline{y}, \overline{\phi})$ the canonical coordinates of $T^*Q$, we have
    $$\psi=\frac{\sin\phi\,\overline{x}-\cos\phi\,\overline{y}}{a}+\frac{\overline{\phi}}{J},\qquad \mathcal{C}=\frac{1}{a^2}+\frac{1}{J}=\frac{a^2+J}{a^2J},$$
    and, by \cref{eq:gammalocal},
\begin{equation*}
    \gamma ( x,y, \phi , \overline{x}, \overline{y}, \overline{\phi}, z) = \Big(x,y, \phi , \pi_{x}, \pi_{y} , \frac{J}{a}\big( \pi_{y}\cos{\phi} - \pi_{x}\sin{\phi}\big), z \Big),
\end{equation*}
where
\begin{align*}
    \pi_{x} &= \Big( 1- \frac{J\sin^{2}{\phi}}{a^{2}+J}\Big)\overline{x} + \frac{J\cos{\phi}\sin{\phi}}{a^{2}+J}\, \overline{y} - \frac{a\sin{\phi}}{a^{2}+J}\, \overline{\phi},\\
    \pi_{y} &= \frac{J\cos{\phi}\sin{\phi}}{a^{2}+J}\,\overline{x}+\Big( 1- \frac{J\cos^{2}{\phi}}{a^{2}+J}\Big)\overline{y}  + \frac{a\cos{\phi}}{a^{2}+J}\, \overline{\phi}.
\end{align*}
\end{enumerate}
The coefficients of $\gamma$ depend only on $\phi$; in particular $\pdv{\gamma^{i}_{j}}{x} = \pdv{\gamma^{i}_{j}}{y}=0$. By \cref{ContNH3}, a function $f \in C^{\infty}(\PQ)$ satisfies the Chetaev condition if and only if
\begin{equation}\label{eq:sleighChetaev}
   \mathrm{Ch}(f):= \frac{\sin{\phi}}{a}\frac{\partial f }{\partial \overline{x}} - \frac{\cos{\phi}}{a}\frac{\partial f }{\partial \overline{y}} + \frac{\partial f }{\partial \overline{\phi}} = 0\qquad\text{on }\MR.
\end{equation}

By \cref{ContNH14}, the Hamiltonian function is
\begin{equation}
    H = \frac{1}{2} \Big(\overline{x}^{2} + \overline{y}^{2} + \frac{\overline{\phi}^{2}}{J}\Big) + \kappa z ,
\end{equation}
so that $\pdv{H}{x}  = \pdv{H}{y} = \pdv{H}{\phi} = 0$. Let us denote by
$$v=\overline{x}\cos\phi+\overline{y}\sin\phi$$
the longitudinal momentum. On $\MR$ we have $\psi=0$ and $X_H(\psi)=\dfrac{v\,\overline{\phi}}{aJ}$, so by \cref{ContNH32} the Lagrange multiplier is
\begin{equation}\label{eq:sleighlambda}
\lambda=\frac{X_H(\psi)}{\mathcal{C}}=\frac{a\,v\,\overline{\phi}}{a^2+J}=\frac{a\,(\overline{x}\cos\phi+\overline{y}\sin\phi)\,\overline{\phi}}{a^2+J}.
\end{equation}
It is proportional to the product of the longitudinal and the angular velocities, as for the classical sleigh, and it does not depend on the friction coefficient. The equations of motion \cref{ContNH36} read
\begin{gather*}
\dot x=\overline{x},\quad \dot y=\overline{y},\quad \dot\phi=\frac{\overline{\phi}}{J},\\
\dot{\overline{x}}=-\kappa\,\overline{x}-\frac{\lambda\sin\phi}{a},\quad
\dot{\overline{y}}=-\kappa\,\overline{y}+\frac{\lambda\cos\phi}{a},\\
\dot{\overline{\phi}}=-\kappa\,\overline{\phi}-\lambda,\quad
\dot z=\overline{T}-\kappa z ,
\end{gather*}
together with $\psi=0$.

\begin{theorem}\label{th:sleigh}
For the Chaplygin sleigh with linear friction and every $f\in C^\infty(\PQ)$, on $\MR$,
$$X_{H,\mathcal{M}}(f)-X_H(f)=-\frac{a\,(\overline{x}\cos\phi+\overline{y}\sin\phi)\,\overline{\phi}}{a^2+J}\ \mathrm{Ch}(f).$$
Consequently, $f$ is a holonomic observable if and only if it satisfies the Chetaev condition \cref{eq:sleighChetaev}.
\end{theorem}
\begin{proof}
The formula follows from \cref{th:multipliers} and \cref{eq:sleighlambda}. On the fibres of $\mathcal{M}$, the functions $v$ and $\overline{\phi}$ are linear coordinates. Indeed, evaluated on the generators of $\mathcal{M}$ in (ii), they give the matrix
$$\begin{pmatrix}\cos\phi & \sin\phi\\ -J\sin\phi/a & J\cos\phi/a\end{pmatrix},$$
whose determinant is $J/a\neq0$. Hence $\lambda\neq0$ on a dense open subset of $\MR$, and \cref{prop:k1} applies.
\end{proof}

For instance, the energy $H$, the kinetic energy $\overline{T}$ and the longitudinal momentum $v$ are holonomic observables, since $\mathrm{Ch}(v)=0$. The angular momentum $\overline{\phi}$ is not holonomic: $\mathrm{Ch}(\overline{\phi})=1$, and indeed $X_{H,\mathcal{M}}(\overline{\phi})-X_H(\overline{\phi})=-\lambda$.

\subsection{The vertical rolling disk: dissipated momenta}\label{sec:disk}

\begin{figure}[h!]
    \centering
    \includegraphics[width=9cm]{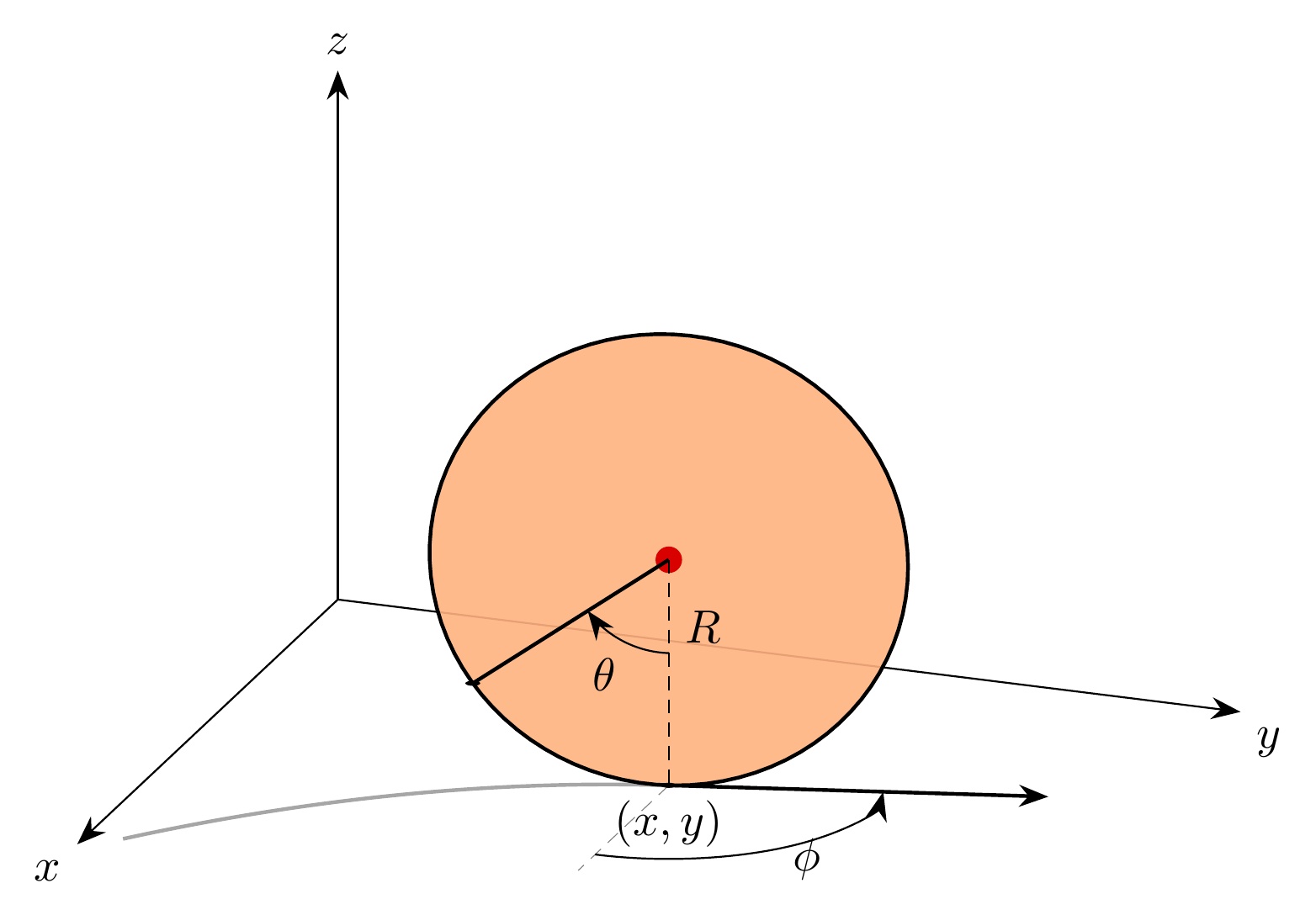}
    \caption{The vertical rolling disk: $(x,y)$ is the contact point, $\phi$ the heading angle, $\theta$ the rotation angle and $R$ the radius. The grey curve is the path of the contact point, tangent to the heading direction.}
    \label{fig:disk}
\end{figure}

Consider a vertical disk of radius $R$ rolling without slipping on the plane, in a medium with linear friction. The configuration space is $Q=\RR^2\times S^1\times S^1$, with coordinates $(x,y,\theta,\phi)$: $(x,y)$ is the contact point, $\theta$ the rotation angle of the disk and $\phi$ its heading angle (\cref{fig:disk}). The Lagrangian is
$$L=\frac m2(\dot x^2+\dot y^2)+\frac I2\dot\theta^2+\frac J2\dot\phi^2-\kappa z,$$
and the constraints are $\dot x=R\cos\phi\,\dot\theta$ and $\dot y=R\sin\phi\,\dot\theta$, i.e.,
$\Phi^1=\dd x-R\cos\phi\,\dd\theta$ and $\Phi^2=\dd y-R\sin\phi\,\dd\theta$ ($k=2$).

Consider the sections of $\mathcal{D}$
$$Y_1=\pdv{}{\phi},\qquad Y_2=R\cos\phi\pdv{}{x}+R\sin\phi\pdv{}{y}+\pdv{}{\theta}.$$
The metric $g=m(\dd x^2+\dd y^2)+I\dd\theta^2+J\dd\phi^2$ does not depend on $\phi$, so $\mathcal{L}_{Y_1}g=0$. On the other hand, $(\mathcal{L}_{Y_2}g)(v,v)=2mR\,v^\phi\big(-\sin\phi\,v^x+\cos\phi\,v^y\big)$, which vanishes for $v\in\mathcal{D}$. Since $Y_1(V)=Y_2(V)=0$, \cref{th:noether} shows that
$$f_{Y_1}=p_\phi,\qquad f_{Y_2}=R\cos\phi\,p_x+R\sin\phi\,p_y+p_\theta$$
are nonholonomic dissipated quantities: $X_{H,\mathcal{M}}(f_{Y_i})=-\kappa f_{Y_i}$. On $\MR$ we have $f_{Y_1}=J\dot\phi$ and $f_{Y_2}=(mR^2+I)\dot\theta$, so both angular velocities decay as $e^{-\kappa t}$. The quotients $p_\phi/f_{Y_2}$, $p_\phi/H$ and $f_{Y_2}/H$ are first integrals of the dissipative nonholonomic dynamics. For $\kappa=0$ we recover the classical first integrals of the rolling disk \cite{BKMM}.

\subsection{A nonholonomic system in a heterogeneous dissipative medium}\label{sec:heterogeneous}

The following example shows that the dependence of the dissipation on the position can change the set of holonomic observables. This effect has no counterpart in the conservative case. Let $Q=\RR^4$ with coordinates $(x,u,y,w)$ and the Euclidean metric, and consider the constraints
$$\dot y=x\,\dot u,\qquad \dot w=u\,\dot x,\qquad\text{i.e.,}\qquad \Phi^1=\dd y-x\,\dd u,\quad \Phi^2=\dd w-u\,\dd x .$$
The distribution $\mathcal{D}$ is spanned by $e_1=\pdv{}{x}+u\pdv{}{w}$ and $e_2=\pdv{}{u}+x\pdv{}{y}$. It is not integrable, since $[e_1,e_2]=\pdv{}{y}-\pdv{}{w}\notin\mathcal{D}$. We take
$$L=\tfrac12\big(\dot x^2+\dot u^2+\dot y^2+\dot w^2\big)-\kappa(x)\,z,\qquad \kappa(x)=\kappa_0+\kappa_1x,$$
so that $\Reeb_Q(H)=\kappa(x)$ is a friction coefficient that varies with the position, as in a heterogeneous medium. Here $\mathcal{C}=\operatorname{diag}(1+x^2,1+u^2)$, $(\nabla_v\Phi^1)(v)=(\nabla_v\Phi^2)(v)=-\dot x\dot u$ and $\operatorname{grad}V=\kappa_1z\pdv{}{x}$. By \cref{eq:lambdaformula},
$$\lambda_1=-\frac{\dot x\dot u}{1+x^2},\qquad \lambda_2=\frac{-\dot x\dot u+\kappa_1\,u\,z}{1+u^2}.$$
\begin{itemize}
\item If $\kappa_1=0$ (homogeneous friction), the reaction set $\mathfrak{R}_q$ is spanned by $\frac{\Phi^1}{1+x^2}+\frac{\Phi^2}{1+u^2}$. Hence $\mathfrak{R}^\circ=\mathcal{D}\oplus\langle Y\rangle$ with
$$Y=(1+x^2)\pdv{}{y}-(1+u^2)\pdv{}{w}.$$
By \cref{th:momentumtype}, $f_Y=(1+x^2)p_y-(1+u^2)p_w$ is a holonomic observable, although it does not satisfy the Chetaev condition.
\item If $\kappa_1\neq0$, then at the points with $u\neq0$ the values of $(\lambda_1,\lambda_2)$ for $(\dot x\dot u,z)\in\RR^2$ span $\RR^2$. Hence $\mathfrak{R}^\circ_q=\mathcal{D}_q$, and the holonomic observables of momentum type are exactly those satisfying the Chetaev condition. In particular, $f_Y$ is no longer holonomic: by \cref{eq:multipliers},
$$X_{H,\mathcal{M}}(f_Y)-X_H(f_Y)=\kappa_1\,u\,z .$$
\end{itemize}
The defect is proportional to the dissipative variable $z$ itself. In the contact description of thermodynamic systems with friction \cite{Simoes2020b,Bravetti2018a}, $z$ is related to the entropy produced by friction. Thus, when the friction coefficient depends on the position, the entropy enters the reaction forces and destroys the holonomic character of $f_Y$.

\subsection{The Chaplygin sphere}\label{sec:sphere}

\begin{figure}[h!]
    \centering
    \includegraphics[width=9cm]{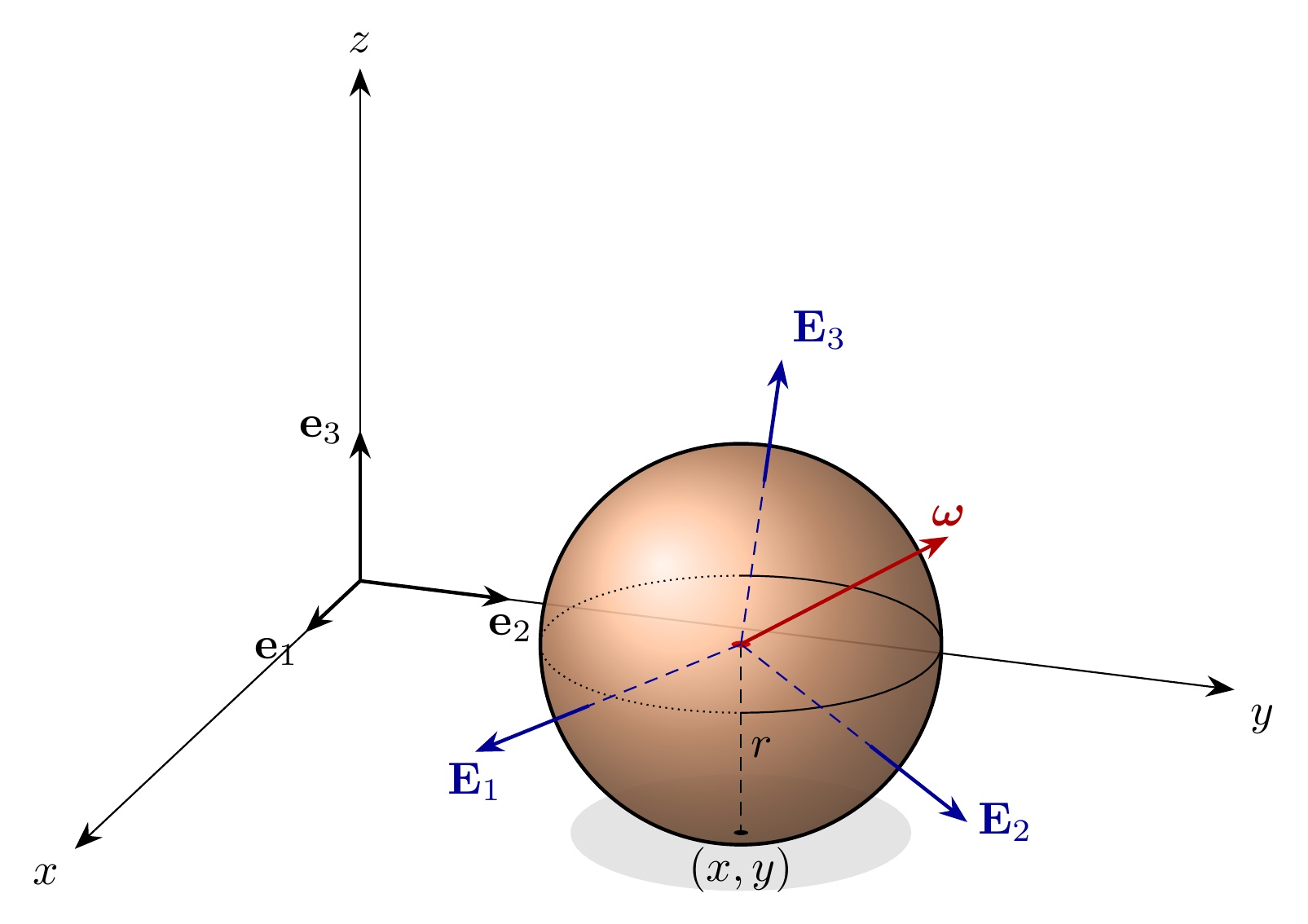}
    \caption{The Chaplygin sphere: a ball of radius $r$ rolling without slipping on the horizontal plane. $\{\mathbf{e}_i\}$ is the space frame, $\mathbf{E}_i=A\mathbf{e}_i$ are the principal axes of the body frame, $\boldsymbol{\omega}$ is the spatial angular velocity and $(x,y)$ is the contact point.}
    \label{fig:sphere}
\end{figure}

Consider a ball of mass $m$ and radius $r$ whose centre of mass coincides with its geometric centre, with principal moments of inertia $I_1,I_2,I_3$ and inertia tensor $\mathbb{I}=\operatorname{diag}(I_1,I_2,I_3)$ in the body frame. The ball rolls without slipping on a horizontal plane, in a medium with linear friction (see \cite{Chaplygin1949,Neimark1972,BLOCH1} for the conservative case). A different dissipative model, with viscous and dry friction acting at the contact point, was studied by Borisov, Kilin and Mamaev in the context of the control of the Chaplygin ball by internal rotors \cite{BKM2013}. The configuration space is $Q=SO(3)\times\RR^2$, with $(A,x,y)$, where $A$ maps the body frame to the space frame and $(x,y)$ is the contact point (\cref{fig:sphere}). We denote by $\mathbf{\Omega}$ the body angular velocity, $\widehat{\mathbf{\Omega}}=A^{-1}\dot A$, and by $\boldsymbol{\omega}=A\mathbf{\Omega}$ the spatial one. Let
$$\mathbf{n}_i=A^{\top}\mathbf{e}_i,\qquad i=1,2,3,$$
be the vectors of the space frame seen from the body, so that $\omega_i=\langle\mathbf{\Omega},\mathbf{n}_i\rangle$ and $\mathbf{n}_3$ is the upward vertical. The Lagrangian is
$$L=\frac m2\big(\dot x^2+\dot y^2\big)+\frac12\langle\mathbb{I}\mathbf{\Omega},\mathbf{\Omega}\rangle-\kappa z,$$
so $g=m(\dd x^2+\dd y^2)+\langle\mathbb{I}\mathbf{\Omega},\mathbf{\Omega}\rangle$, which is left invariant on the factor $SO(3)$.

 The velocity of the contact point is $\dot x\,\mathbf{e}_1+\dot y\,\mathbf{e}_2+\boldsymbol{\omega}\times(-r\mathbf{e}_3)$, so the rolling condition is $\dot x=r\omega_2$, $\dot y=-r\omega_1$. With $(x^1,x^2)=(x,y)$ and
$$\mathbf{u}_a=\mathbf{n}_3\times\mathbf{n}_a,\qquad\text{i.e.,}\qquad \mathbf{u}_1=\mathbf{n}_2,\quad \mathbf{u}_2=-\mathbf{n}_1,$$
the constraints are
$$\Phi^a=\dd x^a-r\,\langle\mathbf{u}_a,\mathbf{\Omega}\rangle,\qquad a=1,2,$$
where $\mathbf{\Omega}$ also denotes the $\RR^3$-valued left Maurer--Cartan form. Hence $k=2$. Let $\mathbf{e}_i^R$ be the right-invariant vector field on $SO(3)$ with $\boldsymbol{\omega}=\mathbf{e}_i$, i.e., the infinitesimal rotation about the spatial axis $\mathbf{e}_i$. Then $\mathcal{D}$ is spanned by the global vector fields
\begin{equation}\label{eq:sphereY}
Y_1=\mathbf{e}_1^R-r\pdv{}{y},\qquad Y_2=\mathbf{e}_2^R+r\pdv{}{x},\qquad Y_3=\mathbf{e}_3^R .
\end{equation}
It is not integrable, since $[Y_2,Y_3]=[\mathbf{e}_2^R,\mathbf{e}_3^R]=-\mathbf{e}_1^R$ and $\Phi^2(\mathbf{e}_1^R)=r\neq0$.

We use the left trivialisation $T^*SO(3)\cong SO(3)\times\RR^3$, so that $p=(p_x,p_y,\mathbf{L})$, where $\mathbf{L}$ is the angular momentum in the body frame. Equivalently, we use the frame $\{\partial_x,\partial_y,\mathbf{e}_i^L\}$ of $TQ$ instead of coordinate fields. This is harmless. The fibre derivative $\pdv{f}{p}\in T_qQ$ is intrinsic, and so are the conditions $\Phi^a\big(\pdv{f}{p}\big)=0$ of \cref{ContNH3} and $\Lambda\big(\pdv{f}{p}\big)=0$ of \cref{eq:holpointwise}. In this frame $\pdv{f}{p}=\pdv{f}{p_x}\partial_x+\pdv{f}{p_y}\partial_y+\pdv{f}{L_i}\mathbf{e}_i^L$. The Hamiltonian is
$$H=\frac{p_x^2+p_y^2}{2m}+\frac12\langle\mathbf{L},\mathbb{I}^{-1}\mathbf{L}\rangle+\kappa z,$$
and we write $\mathbf{\Omega}=\mathbb{I}^{-1}\mathbf{L}$ on the phase space. By \cref{eq:psi} and \cref{ContNH31},
$$\psi^a=\frac{p_a}{m}-r\,\langle\mathbf{u}_a,\mathbb{I}^{-1}\mathbf{L}\rangle,\qquad \mathcal{C}_{ab}=\frac{\delta_{ab}}{m}+r^2\langle\mathbf{u}_a,\mathbb{I}^{-1}\mathbf{u}_b\rangle,$$
where $(p_1,p_2)=(p_x,p_y)$. The matrix $\mathcal{C}^{-1}$ is the effective mass of the ball at the contact point. The projection \cref{eq:gammalocal} is
$$\gamma(A,x,y,p_x,p_y,\mathbf{L},z)=\Big(A,x,y,\ p_a-\mathcal{C}^{ab}\psi^b,\ \mathbf{L}+r\,\mathcal{C}^{ab}\psi^b\,\mathbf{u}_a,\ z\Big).$$
Unless $\mathbb{I}$ is a multiple of the identity, $\mathcal{C}$ depends on $A$ through $\mathbf{n}_1,\mathbf{n}_2$. Even if it is, $\gamma$ depends on $A$ through the vectors $\mathbf{u}_a$. So \cref{rem:constant} does not apply. A function $f$ satisfies the Chetaev condition if and only if
\begin{equation}\label{eq:sphereChetaev}
\pdv{f}{p_a}-r\,\Big\langle\mathbf{u}_a,\pdv{f}{\mathbf{L}}\Big\rangle=0\quad\text{on }\MR,\qquad a=1,2.
\end{equation}

\paragraph{Equations of motion and reaction force.}
Since $\mathbf{n}_i=A^\top\mathbf{e}_i$, along any curve $\dot{\mathbf{n}}_i=\mathbf{n}_i\times\mathbf{\Omega}$, and hence also $\dot{\mathbf{u}}_a=\mathbf{u}_a\times\mathbf{\Omega}$. In the left trivialisation, the free contact equations \cref{ContNH35} for the left-invariant kinetic energy are the Euler equations with linear damping, $\dot{\mathbf{L}}=\mathbf{L}\times\mathbf{\Omega}-\kappa\mathbf{L}$. The constrained equations \cref{ContNH36} read
\begin{gather*}
\dot A=A\,\widehat{\mathbf{\Omega}},\qquad \dot x^a=\frac{p_a}{m},\qquad \dot p_a=-\kappa\,p_a-\lambda_a,\\
\dot{\mathbf{L}}=\mathbf{L}\times\mathbf{\Omega}-\kappa\mathbf{L}+r\,\lambda_a\mathbf{u}_a,\qquad \dot z=\overline{T}-\kappa z,
\end{gather*}
together with $\psi^1=\psi^2=0$. Thus $-(\lambda_1,\lambda_2)$ is the horizontal force exerted by the plane at the contact point, and $r\lambda_a\mathbf{u}_a$ is its torque about the centre. Differentiating $\psi^a$ along $X_H$,
$$X_H(\psi^a)=-\kappa\,\psi^a-r\,\langle\mathbf{u}_a,\mathbf{W}\rangle,\qquad \mathbf{W}=\mathbb{I}^{-1}\big(\mathbb{I}\mathbf{\Omega}\times\mathbf{\Omega}\big).$$
So, by \cref{ContNH32}, on $\MR$,
\begin{equation}\label{eq:spherelambda}
\lambda_a=-r\,\mathcal{C}^{ab}\,\big\langle\mathbf{u}_b,\ \mathbb{I}^{-1}\big(\mathbb{I}\mathbf{\Omega}\times\mathbf{\Omega}\big)\big\rangle .
\end{equation}
Note that $\mathbf{W}$ is the angular acceleration of a free rigid body. In accordance with \cref{prop:lambdaformula}, the reaction force does not depend on $\kappa$.

\paragraph{Holonomic observables.}

\begin{proposition}\label{prop:sphereHol}
Consider the Chaplygin sphere with linear friction.
\begin{enumerate}[(i)]
\item If $\mathbb{I}$ is not a multiple of the identity, then $\mathfrak{R}^\circ_q=\mathcal{D}_q$ on a dense open subset of $Q$. Consequently, an observable of momentum type is holonomic if and only if it satisfies the Chetaev condition \cref{eq:sphereChetaev}.
\item If $\mathbb{I}=I\,\mathrm{Id}$ (for instance, for a homogeneous ball, $I=\frac25mr^2$), then $\lambda_1=\lambda_2=0$ on $\MR$. Consequently, $X_{H,\mathcal{M}}={X_H}_{\vert\MR}$, every observable is holonomic, and $\MR$ is invariant under the free contact flow.
\end{enumerate}
\end{proposition}
\begin{proof}
Fix $q=(A,x,y)$. The fibre $\mathcal{M}_q$ is parametrised by $\mathbf{\Omega}\in\RR^3$, and $\mathbf{u}_1,\mathbf{u}_2$ is an orthonormal basis of $\mathbf{n}_3^\perp$. Let $\mathcal{W}$ be the linear span of $\{\mathbf{W}(\mathbf{\Omega})\mid\mathbf{\Omega}\in\RR^3\}$. By \cref{eq:spherelambda} and the invertibility of $\mathcal{C}$, $\mathfrak{R}_q$ spans $\ann{\mathcal{D}}_q$ if and only if the orthogonal projection of $\mathcal{W}$ onto $\mathbf{n}_3^\perp$ is onto. In body coordinates, in which the principal axes $\mathbf{E}_i$ are the standard basis vectors,
$$\mathbb{I}\mathbf{\Omega}\times\mathbf{\Omega}=\big((I_2-I_3)\Omega_2\Omega_3,\ (I_3-I_1)\Omega_3\Omega_1,\ (I_1-I_2)\Omega_1\Omega_2\big),$$
so $\mathcal{W}$ is spanned by the $\mathbf{E}_i$ with $I_j\neq I_k$, where $\{i,j,k\}=\{1,2,3\}$.
(i) If the $I_i$ are pairwise distinct, $\mathcal{W}=\RR^3$. If exactly two of them coincide, say $I_1=I_2\neq I_3$, then $\mathcal{W}=\langle\mathbf{E}_1,\mathbf{E}_2\rangle$. Its projection onto $\mathbf{n}_3^\perp$ is onto if and only if $\langle\mathbf{n}_3,\mathbf{E}_3\rangle\neq0$, i.e., if the axis of symmetry is not horizontal, and this holds on a dense open set. In both cases $\mathfrak{R}^\circ_q=\mathcal{D}_q$ on a dense open set $U$. A section $Y$ of $\mathfrak{R}^\circ$ is then tangent to $\mathcal{D}$ on $U$, and hence everywhere by continuity. The statement follows from \cref{th:momentumtype}.
(ii) If $\mathbb{I}=I\,\mathrm{Id}$, then $\mathbb{I}\mathbf{\Omega}\times\mathbf{\Omega}=0$, so $\lambda=0$ by \cref{eq:spherelambda}. The rest follows from \cref{th:multipliers} and \cref{ContNH32}.
\end{proof}

In case (ii) the momenta $p_x$, $p_y$ and the components of $\mathbf{L}$ are holonomic, although they do not satisfy \cref{eq:sphereChetaev}; for instance, $\Phi^1(\partial_x)=1$. Without friction, it is classical that a homogeneous ball rolls on a plane in uniform motion, as a free rigid body, and the plane exerts no tangential force. Linear friction damps the translational and the rotational velocities of a free homogeneous ball at the same rate $\kappa$, so the rolling condition is still preserved and the reaction force still vanishes. The novelty is not the behaviour of the ball itself, but what it shows about the theory. Hence \cref{prop:k1} has no analogue without its hypothesis on the multipliers, and the converse of \cref{rem:constant} fails.

In case (i), the holonomic observables that are not of momentum type still form a larger set than the Chetaev ones, as predicted by \cref{th:algebraic}(iv) for $k=2$. Let $\beta_a=X_H(\psi^a)$, a function on the whole phase space, and $f=\beta_2\psi^1-\beta_1\psi^2$. On $\MR$ we have $\beta=\mathcal{C}\lambda$, so $X_H(f)=\beta_2\beta_1-\beta_1\beta_2=0$ and $f$ is holonomic. However, its fibre derivative satisfies $\Phi^c\big(\pdv{f}{p}\big)=\mathcal{C}_{c1}\beta_2-\mathcal{C}_{c2}\beta_1$, which does not vanish where $\lambda\neq0$.

\paragraph{Dissipated angular momentum.}
Let
$$K_1=\langle\mathbf{L},\mathbf{n}_1\rangle-r\,p_y,\qquad K_2=\langle\mathbf{L},\mathbf{n}_2\rangle+r\,p_x,\qquad K_3=\langle\mathbf{L},\mathbf{n}_3\rangle,$$
and $\mathbf{K}=K_i\,\mathbf{e}_i$. On $\MR$ we have $p_x=mr\,\omega_2$ and $p_y=-mr\,\omega_1$, so
$$\mathbf{K}=A\Big(\mathbb{I}\mathbf{\Omega}+mr^2\,\mathbf{n}_3\times(\mathbf{\Omega}\times\mathbf{n}_3)\Big).$$
This is the angular momentum of the ball with respect to the contact point, written in the space frame. For $\kappa=0$ it is the classical conserved quantity of Chaplygin \cite{Chaplygin1949,BLOCH1}.

\begin{proposition}\label{prop:sphereK}
For the Chaplygin sphere with linear friction and any inertia tensor, $K_1,K_2,K_3$ are nonholonomic dissipated quantities:
$$X_{H,\mathcal{M}}(K_i)=-\kappa\,K_i,\qquad\text{so that}\qquad \mathbf{K}(t)=e^{-\kappa t}\,\mathbf{K}(0).$$
Consequently, $K_i/K_j$ and $K_i/H$ are first integrals of the dissipative nonholonomic dynamics, and so is $|\mathbf{K}|^2/\overline{T}$.
\end{proposition}
\begin{proof}
The right-invariant field $\mathbf{e}_i^R$ pairs with $\mathbf{L}$ as $\langle\mathbf{L},\operatorname{Ad}_{A^{-1}}\mathbf{e}_i\rangle=\langle\mathbf{L},\mathbf{n}_i\rangle$, so $K_i=f_{Y_i}$ for the vector fields \cref{eq:sphereY}. Right-invariant vector fields generate left translations, which are isometries of $g$, and $\partial_x,\partial_y$ are Killing too. Hence $\mathcal{L}_{Y_i}g=0$. Moreover $Y_i(V)=Y_i(\kappa z)=0$, and $Y_i$ is a section of $\mathcal{D}\subseteq\mathfrak{R}^\circ$. Conditions (a) and (b) of \cref{th:noether} hold, so (c) holds, with $\pdv{V}{z}=\kappa$. The quotients are first integrals by \cref{prop:dissipated}. Finally, $\overline{T}$ is holonomic (\cref{cor:energy}) and $X_H(\overline{T})=-\kappa\,p_i\pdv{\overline{T}}{p_i}=-2\kappa\overline{T}$, so $X_{H,\mathcal{M}}(|\mathbf{K}|^2/\overline{T})=0$.
\end{proof}

\begin{remark}\label{rem:reparam}
The exponential law $\mathbf{K}(t)=e^{-\kappa t}\mathbf{K}(0)$ also follows from an elementary observation, which we include only for completeness. For constant $\kappa$ the multipliers \cref{eq:spherelambda} are quadratic in the velocities. Hence, if $(A_0,x_0,y_0)(s)$ is a solution with $\kappa=0$, then
$$(A,x,y)(t)=(A_0,x_0,y_0)\big(\tau(t)\big),\qquad \tau(t)=\frac{1-e^{-\kappa t}}{\kappa},$$
is the solution with friction and the same initial velocities. The same argument works for every system of \cref{sec:contact_jacobi} with $V=\kappa z$ and constant $\kappa$. The damped ball therefore runs along the trajectory of the conservative one, but only covers the arc $0\le s<1/\kappa$. This time reparametrization is a general feature of purely kinetic motion with linear friction, with or without constraints, and is not specific to the contact formalism. What the contact framework adds is \cref{prop:sphereK}: the decay holds at the level of the observables $K_i$ for any inertia tensor, and it follows from the Noether theorem without integrating the equations.
\end{remark}

\paragraph{A homogeneous ball in a heterogeneous medium.}
As in \cref{sec:heterogeneous}, let $\mathbb{I}=I\,\mathrm{Id}$ and $\kappa(x)=\kappa_0+\kappa_1x$, i.e., $V=\kappa(x)\,z$. Now $\mathcal{C}=\big(\frac1m+\frac{r^2}{I}\big)\mathrm{Id}$, $\operatorname{grad}_gV=\frac{\kappa_1z}{m}\partial_x$, and the first term of \cref{eq:lambdaformula} vanishes by \cref{prop:sphereHol}(ii). Hence
$$\lambda_1=-\frac{\kappa_1\,I\,z}{I+mr^2},\qquad \lambda_2=0 .$$
If $\kappa_1\neq0$, the reaction set is $\mathfrak{R}_q=\langle\Phi^1\rangle$ and $\mathfrak{R}^\circ=\mathcal{D}\oplus\langle\partial_y\rangle$. Therefore $p_y$ (and $\langle\mathbf{L},\mathbf{n}_1\rangle=f_{Y_1+r\partial_y}$) is still holonomic, while $p_x$ is not:
$$X_{H,\mathcal{M}}(p_x)-X_H(p_x)=\frac{\kappa_1\,I}{I+mr^2}\,z .$$
The defect is again proportional to $z$, and it appears only along the gradient of the friction coefficient. In \cref{th:noether}, $Y_1(V)=Y_3(V)=0$, but $Y_2(V)=r\kappa_1z$. Hence
$$X_{H,\mathcal{M}}(K_i)=-\kappa(x)\,K_i\quad(i=1,3),\qquad X_{H,\mathcal{M}}(K_2)=-\kappa(x)\,K_2-r\kappa_1z .$$
So $K_1/H$, $K_3/H$ and $K_1/K_3$ remain first integrals, but $K_2$ is no longer dissipated.

\section{Conclusions and future work}\label{sec:conclusions}

We have studied the evolution of observables in nonholonomic contact Hamiltonian systems of mechanical type by means of the contact Eden bracket. The constrained evolution of an observable $f$ is the unconstrained evolution of $f\circ\gamma$. Holonomic observables, those whose evolution is not affected by the constraints, are characterised by the condition that the reaction force does not act on them. Observables satisfying the Chetaev condition form a subalgebra of holonomic observables on which the contact Eden bracket coincides with the Jacobi bracket. This subalgebra is never closed under the bracket, and on momenta its closure is equivalent to the integrability of the constraints.

For several constraints, the holonomic observables of momentum type are governed by the contact reaction-annihilator distribution. In the contact setting this distribution collects the reaction forces for all values of the dissipative variable. As a consequence, a dissipation that depends on the position can reduce the set of holonomic observables, as in the heterogeneous medium of \cref{sec:heterogeneous} and for the Chaplygin sphere (\cref{sec:sphere}). Conversely, a vanishing reaction force can make every observable holonomic even for nonholonomic constraints, as happens for the homogeneous ball. Finally, the nonholonomic contact Noether theorem shows that horizontal symmetries produce momenta that are dissipated at the same rate as the energy, so that their quotients are first integrals.

Several questions remain open. One is to determine when the derivatives $X_H(f)$ of a holonomic observable $f$ are again holonomic. Since $X_{H,\mathcal{M}}$ is only defined on $\MR$, this requires suitable extensions of the constrained vector field. Another is the extension of these results to gauge momenta, i.e., momenta of sections of $\mathfrak{R}^\circ$ with coefficients depending on the configuration, as in \cite{FGS2008}. A natural further step is the quantisation of holonomic observables, in the spirit of Eden's second paper \cite{eden2}. Finally, the same programme can be carried out for nonholonomic systems on Lie algebroids and for genuine thermodynamic systems with constraints, described by evolution vector fields.

\section*{Acknowledgments}

M. de Le\'on and V. M. Jiménez acknowledge financial support from the Spanish Ministry of Science, Innovation and Universities under grant PID2022-137909NB-C21 and the Severo Ochoa Program for Centers of Excellence in R\&D (CEX2023-001347-S).

\bibliographystyle{plain}
\bibliography{Library}

\end{document}